\documentclass[aap,preprint]{imsart}
\RequirePackage{amsthm,amsmath,amsfonts,amssymb,mathtools,booktabs,microtype}
\RequirePackage[numbers,sort&compress]{natbib}
\RequirePackage[hidelinks]{hyperref}
\hypersetup{pdftitle={Optimal adaptive approximation of the Cox-Ingersoll-Ross diffusion}}
\startlocaldefs
\usepackage{xcolor}
\numberwithin{equation}{section}
\newtheorem{theorem}{Theorem}[section]
\newtheorem{lemma}[theorem]{Lemma}
\newtheorem{proposition}[theorem]{Proposition}
\theoremstyle{definition}
\newtheorem{construction}[theorem]{Construction}
\newcommand{\E}{\mathbb E}\newcommand{\Pp}{\mathbb P}\newcommand{\R}{\mathbb R}
\newcommand{\ind}{\mathbf 1}\newcommand{\eqe}{e^{\rm eq}_{n,1}}
\newcommand{\fwde}{e^{\rm fwd}_{n,1}}\newcommand{\ade}{e^{\rm ad}_{n,1}}
\newcommand{\ee}{\mathrm e}
\allowdisplaybreaks[2]
\endlocaldefs
\setpkgattr{abstract}{width}{.85\textwidth}
\begin{document}
\begin{frontmatter}
\title{The role of observation order in the optimal strong
approximation of Cox--Ingersoll--Ross processes}

\runtitle{Optimal strong approximation of CIR processes}
\pdfsubject{Terminal mean absolute error under forward and retrospective Brownian sampling}
\begin{aug}
\author{\fnms{Chunbin} \snm{Li}%
  \ead[label=e1]{lichunbin@seu.edu.cn}}
\author{\fnms{Yongyuan} \snm{Qiao}%
  \ead[label=e2]{Qiaoyongyuan@seu.edu.cn}}
\author{\fnms{Shuhan} \snm{Zhang}%
  \ead[label=e3]{zhangshuhan@seu.edu.cn}}

\address{School of Mathematics, Southeast University,
  Nanjing 211189, China\\
  \printead{e1,e2,e3}}
\end{aug}

\runauthor{C. Li, Y. Qiao and S. Zhang}
\pdfauthor{Chunbin Li, Yongyuan Qiao and Shuhan Zhang}
\begin{abstract}
We study strong \(L^1\) approximation of the
Cox--Ingersoll--Ross process at the terminal time.
For every Feller index \(\nu>0\), we determine the optimal
convergence rates using at most \(n\) observations of the
driving Brownian motion on average.
Adaptive sampling that may revisit earlier intervals
attains the optimal order
\(n^{-1}\) for every \(\nu>0\), answering in the affirmative
a question of Hefter, Herzwurm and M\"uller-Gronbach
(2019) \cite{HHM19}.
For forward adaptive sampling with strictly increasing observation
times, the minimal mean absolute error is of the same order
for \(\nu\ge1/2\) but of exact order \(n^{-\nu/(1-\nu)}\)
for \(0<\nu<1/2\).
The order in which observations are made thus changes
the optimal adaptive rate precisely when \(0<\nu<1/2\).
In this regime, the forward lower bound follows from coupling
unobserved Brownian bridges at successive joint returns of two
solutions to zero.
The same joint returns guide our retrospective
algorithm, which uses subsequent
Brownian increments to detect coalescence and guide the
refinement of earlier intervals.
For equidistant sampling, we prove that the minimal \(L^1\)
error is of order \(n^{-\min\{\nu,1\}}\) for \(\nu\ne1\)
and \(n^{-1}\log n\) for \(\nu=1\).
This confirms the polynomial exponent conjectured by
Hefter and Jentzen (2019) \cite{HJ19} and shows that the
logarithmic factor at the critical index \(\nu=1\)
is unavoidable.
\end{abstract}

\end{frontmatter}

\section{Introduction}\label{sec:intro}

Cox, Ingersoll and Ross \cite{CIR85} proposed the square-root diffusion
as a model for the short rate, and the same diffusion models the
instantaneous variance in the Heston model \cite{H93}.
For \(T>0\), \(\kappa,\mu,\sigma>0\), and a deterministic initial
value \(v_0>0\), we consider the Cox--Ingersoll--Ross (CIR) equation
driven by a one-dimensional standard Brownian motion \(B\),
\[
 \mathrm dV_t=\kappa(\mu-V_t)\,\mathrm dt
              +\sigma\sqrt{V_t}\,\mathrm dB_t,\qquad
 V_0=v_0,\qquad 0\le t\le T,
\]
where \(\kappa\) is the speed of mean reversion, \(\mu\) is the
long-run mean, and \(\sigma\) is the volatility parameter.
Although the diffusion coefficient \(\sigma\sqrt{x}\) vanishes
at zero and its derivative tends to infinity as \(x\downarrow0\),
the CIR equation admits a unique nonnegative strong solution \(V\)
\cite{YW71}.
The explicit transition law of \(V\) allows exact sampling from
the distribution of \(V_T\) \cite{CIR85,BK06}.
The distribution of \(V_T\) alone, however, does not determine
\(V_T\) as a function of the driving Brownian motion \(B\).
Here we seek to approximate \(V_T\) in \(L^1\) from finitely
many point evaluations of \(B\).

The process \(V\) hits zero before \(T\) with positive probability
if and only if the Feller index
\[
 \nu=\frac{2\kappa\mu}{\sigma^2}
\]
satisfies \(0<\nu<1\) \cite{F51,CIR85}.
In this regime, a difficulty in the strong approximation
of \(V_T\) is to control the effect of errors incurred
near the attainable boundary at zero on the terminal value.
This raises the question of where the driving Brownian motion
should be observed. We compare three ways of choosing the
observation times: an equidistant grid, adaptive choices in
strictly increasing order, and adaptive choices that may revisit
earlier intervals, which we call unrestricted adaptive sampling.
We ask two questions about the \(L^1\) approximation of \(V_T\)
from at most \(n\) observations of \(B\) on average.

\smallskip
\noindent\emph{(Q1)}
Does requiring strictly increasing observation times reduce the
optimal rate of convergence for adaptive algorithms?

\smallskip
\noindent\emph{(Q2)}
Are the known lower bounds of order \(n^{-\min\{\nu,1\}}\) for
equidistant sampling and \(n^{-1}\) for unrestricted adaptive
sampling sharp for every \(\nu>0\)?

\smallskip

We begin with equidistant sampling, the setting of the first
part of (Q2).
Strong approximations of \(V\) can be constructed either by
applying modified Euler or Milstein schemes directly to the CIR
equation \cite{HM05,BBD08,HH18,CR18,CR20} or by discretizing the
equation for the Lamperti transform of \(V\)
\cite{DNS12,A13,NS14,CJM16}.
On an equidistant grid with \(n\) steps, the truncated Milstein
scheme analyzed in \cite{HH18} yields a mean absolute error bound
of order \(n^{-\min\{\nu,1/2\}}\), with an additional logarithmic
factor at \(\nu=1/2\).
In this borderline case, a bound of order \(n^{-1/2}\) without
the logarithmic factor was obtained in \cite{HHR25} by representing
\(V\) as the square of a reflected Ornstein--Uhlenbeck process.
For \(\nu>2\), first-order convergence has been established for
a drift-implicit Euler scheme \cite{A13}.

For equidistant sampling, the conjectured optimal polynomial
exponent is \(\min\{\nu,1\}\) \cite{HJ19,HHM19}.
That no larger exponent is attainable follows from two lower
bounds.
For \(0<\nu<1\), the lower error bound of order \(n^{-\nu}\)
in \cite{HJ19} applies to every approximation based on \(n\)
equidistant observations of \(B\), whereas the lower bound of
order \(n^{-1}\) in \cite{HHM19} holds for every \(\nu>0\),
even for adaptive algorithms using at most \(n\) observations
on average.
The preceding upper and lower bounds match for
\(0<\nu\le1/2\) and \(\nu>2\).
Summing the mean absolute local errors as in \cite{HH18}
yields at best order \(1/2\), even away from zero, whereas
Alfonsi's first-order analysis \cite{A13} requires
\(\sup_{0\le t\le T}\E[V_t^{-2}]<\infty\), which holds
only for \(\nu>2\).
For \(1/2<\nu\le2\), the Lean~4 proof in \cite{LTSCIR26}
gives the equidistant upper bound
\(C_\varepsilon n^{-\min\{\nu,1\}+\varepsilon}\)
for every \(\varepsilon>0\).
Closing this gap is the first part of (Q2).

Question (Q1) first requires the optimal rate of forward
adaptive sampling, in which observation times are chosen
adaptively in strictly increasing order.
Such forward adaptive schemes can take smaller steps where the
coefficients are less regular \cite{HMR00,LMS07,NSS19,Y22}.
For certain scalar SDEs with discontinuous drift, a forward
adaptive scheme attains order one in the strong approximation
of the terminal value \cite{Y22}, whereas the optimal rate
with fixed observation times is \(3/4\) \cite{MGY22,MGY23}.
For the CIR equation, the available strong convergence results
for adaptive Euler and splitting schemes are expressed in terms
of the maximum step size.
An adaptive Euler scheme applied to the Lamperti-transformed
equation attains order \(1/2\) for \(\nu>4\) \cite{KLM22},
while the adaptive splitting schemes in \cite{KL23} and
\cite{KH25} attain order \(1/4\) for \(\nu>2\) and order
\(1/2\) for \(\nu>3\), respectively.
All three analyses rely on inverse moment estimates and cover
only parameter ranges in which equidistant sampling already
attains order one.
For \(0<\nu<1/2\), Kelly and Lord \cite{KL23} proposed a
modification of their splitting scheme near zero and derived
a local error bound, leaving global convergence open.
The difficulty in this regime is to control both the expected
number of small steps and the accumulation of local errors
near zero.
None of the results above measures the cost by the number of
observations, so the forward adaptive rate in (Q1) has not been
determined for \(0<\nu<1\).

Without the restriction to strictly increasing observation
times, an adaptive algorithm may use later observations to
decide which earlier intervals to refine \cite{GL97}.
M\"uller-Gronbach used coarse-grid observations both to guide
refinement for uniform path approximation \cite{MG02} and to
estimate the effect of local errors on the terminal value
\cite{MG04}.
The potential gain over fixed observation times is illustrated
by a system of SDEs constructed by M\"uller-Gronbach and
Yaroslavtseva \cite{MGY18}, for which adaptive refinement
attains order one in \(L^1\) although no positive polynomial
rate is attainable with fixed observation times.
For the squared Bessel process of dimension one, the optimal
equidistant rate is \(1/2\), yet Hefter and Herzwurm \cite{HH17}
attained any prescribed polynomial rate by adaptively
approximating the Brownian minimum \cite{CHH17}.
Neither example settles whether the respective adaptive rates
can be attained with strictly increasing observation times.
Adaptivity does not always help, however: for scalar autonomous
SDEs with smooth coefficients, the error of adaptive algorithms can
decay arbitrarily slowly \cite{QLC26}.
For the CIR process with \(\kappa>0\), the lower bound of
order \(n^{-1}\) rules out rates higher than one even for
adaptive algorithms.
Hefter, Herzwurm, and M\"uller-Gronbach
\cite[Section~7.1.1]{HHM19} therefore asked whether order one
is attainable for \(0<\nu<1/2\) with at most \(n\)
observations of \(B\) on average.
Their question is the second part of (Q2) for \(0<\nu<1/2\),
and its answer also gives the unrestricted rate needed in (Q1).

We answer both questions by determining the exact asymptotic
orders of the minimal \(L^1\) errors for equidistant, forward
adaptive, and unrestricted adaptive sampling.
To simplify the equation, we follow \cite{HJ19,HHM19} and
rescale time and space by setting
\[
 X_t=\frac{4V_{Tt}}{\sigma^2T},\qquad
 W_t=\frac{B_{Tt}}{\sqrt T},\qquad 0\le t\le1.
\]
Under this change of variables, \(W\) is a standard Brownian
motion and \(X\) satisfies
\begin{equation}\label{eq:sde}
 \mathrm dX_t=(d-bX_t)\,\mathrm dt
              +2\sqrt{X_t}\,\mathrm dW_t,\qquad
 X_0=x_0,\qquad 0\le t\le1,
\end{equation}
where \(d=2\nu\), \(b=\kappa T\), and \(x_0=4v_0/(\sigma^2T)\).
Since the rescaling preserves the number and order of observations
and changes the mean absolute error only by a constant factor,
it suffices to consider the approximation of \(X_1\) from point
evaluations of \(W\).
As in \cite{MG04,HHM19}, we consider real-valued approximations
\(\widehat X_1\) of \(X_1\) based on \(N\) such evaluations
and seek to minimize
\[
 \E|X_1-\widehat X_1|
 \qquad\text{subject to}\qquad
 \E N\le n.
\]

For \emph{equidistant sampling}, the observation times are fixed
at \(t_k=k/n\), \(k=1,\ldots,n\).
An \emph{adaptive algorithm}, by contrast, may use past observations
and a random seed independent of \(W\) to choose each observation
time and decide when to stop (see Section~\ref{sec:notation}).
We distinguish two classes of adaptive algorithms according to
the order in which observations are taken.
Under \emph{forward adaptive sampling}, the observation times
must satisfy
\[
 0=t_0<t_1<\cdots<t_N\qquad\text{almost surely}.
\]
This restriction is absent under \emph{unrestricted adaptive
sampling}, where the algorithm may also revisit earlier intervals.
We denote the minimal \(L^1\) errors for equidistant, forward
adaptive, and unrestricted adaptive sampling by \(\eqe\),
\(\fwde\), and \(\ade\), respectively.
The nesting of these three classes implies
\[
 \ade\le\fwde\le\eqe.
\]

\begin{theorem}\label{thm:main}
For fixed \(x_0,b,\nu>0\), the minimal \(L^1\) errors for
approximating \(X_1\) in \eqref{eq:sde} have the exact
asymptotic orders given in the following table.
\begin{equation}\label{eq:orders}
 \begin{array}{lccc}
 \toprule
 \nu          & \eqe          & \fwde             & \ade\\
 \midrule
 0<\nu<1/2    & n^{-\nu}      & n^{-\nu/(1-\nu)}  & n^{-1}\\
 1/2\le\nu<1  & n^{-\nu}      & n^{-1}             & n^{-1}\\
 \nu=1        & n^{-1}\log n  & n^{-1}             & n^{-1}\\
 \nu>1        & n^{-1}        & n^{-1}             & n^{-1}\\
 \bottomrule
 \end{array}
\end{equation}
\end{theorem}

We draw three conclusions from Theorem~\ref{thm:main}.
\begin{enumerate}
\item
Requiring strictly increasing observation times reduces the
optimal adaptive rate precisely when \(0<\nu<1/2\).
This answers (Q1).
Since \(\nu<\nu/(1-\nu)<1\) in this range, forward adaptive
sampling improves on equidistant sampling, and revisiting
earlier intervals improves the rate further.
For \(1/2\le\nu<1\), forward adaptive sampling attains order
one even though the process can still hit zero.

\item
The optimal polynomial exponent for equidistant sampling is
\(\min\{\nu,1\}\), as conjectured in \cite{HJ19,HHM19}.
This answers the first part of (Q2): the equidistant
lower bound is sharp except at \(\nu=1\),
where an additional factor \(\log n\) is unavoidable.
Forward adaptive sampling removes this factor.

\item
Unrestricted adaptive sampling attains order one for every
\(\nu>0\), answering the question in \cite{HHM19} in the
affirmative.
The lower bound in the second part of (Q2) is therefore sharp.
\end{enumerate}

We outline the proof of Theorem~\ref{thm:main}.
For the forward adaptive lower bound in the range \(0<\nu<1/2\),
we fix a forward algorithm and couple two Brownian motions.
At successive joint returns of the CIR solutions to zero,
we resample Brownian bridges on intervals the algorithm skips.
The algorithm thus observes the same data on both Brownian
paths, yet the terminal values of the CIR solutions differ
with positive probability.
Couplings of unobserved Brownian fluctuations also yield the
lower bounds in \cite{HJ19,QLC26}. 
For the matching forward adaptive upper bounds, we control both the
expected number of observations and the accumulation of local
errors by estimating how much time the numerical approximation
spends near zero.
For \(0<\nu<1/2\), balancing cost and error yields the exponent
\(\nu/(1-\nu)\), whereas at \(\nu=1/2\) we avoid a logarithmic
loss by representing \(\sqrt X\) as a reflected
Ornstein--Uhlenbeck process \cite{HH17,HHR25}.

The coupling in the lower bound also suggests when to revisit an earlier interval.
For two CIR solutions driven by the same Brownian motion,
comparison and pathwise uniqueness imply that the solutions
coincide from the time the larger one hits zero, so a local
error may leave the terminal value unchanged.
Our retrospective algorithm therefore uses later observations
of \(W\) to test for coalescence and decide which earlier
intervals to refine.

For equidistant sampling with \(\nu\ge1/2\), we avoid summing
the mean absolute local errors by applying It\^o's formula to
a smooth approximation of the absolute error.
Near zero, the resulting estimate involves a truncated inverse
moment in place of the second inverse moment required in
\cite{A13}.
At \(\nu=1\), this truncated moment gives rise to the factor
\(\log n\) in the upper bound.
To establish the matching lower bound at this index, we use
time reversal and a stochastic time change to estimate the
sensitivity of \(X_1\) to the unobserved Brownian bridges.

After introducing the splitting scheme and stating the error
bounds for equidistant sampling in Section~\ref{sec:preliminaries},
we turn to forward adaptive sampling.
Sections~\ref{sec:lower} and~\ref{sec:square} establish the lower
and upper bounds, respectively, with a separate argument for
\(\nu=1/2\) in Section~\ref{sec:half}.
We then construct and analyze the retrospective algorithm for
\(0<\nu<1/2\) in Section~\ref{sec:retrospective}.
The proofs of the bounds stated in Section~\ref{sec:equidistant}
are deferred to Appendix~\ref{eqapp:sec}.

\section{Preliminaries and equidistant approximation}
\label{sec:preliminaries}

\subsection{Notation}
\label{sec:notation}

We write \(\Pp\) and \(\E\) for probability and expectation
and set \(\|Z\|_p=(\E|Z|^p)^{1/p}\) for \(1\le p<\infty\).
Let \(\mathcal F_t=\sigma(W_s:0\le s\le t)\) for \(0\le t\le1\).
All three classes allow a random seed \(\xi\) independent of \(W\).
Let \(t_1,\ldots,t_N\) be the observation times in the order
in which the algorithm samples \(W\). An observation at \(1\) counts towards \(N\).
Set \(t_0=0\) and, for
convenience, \(t_j=t_N\) for \(j>N\). The information available
after \(k\) observations is
\[
 \mathcal D_k=\sigma\bigl(\xi,(t_j,W_{t_j})_{1\le j\le k}\bigr),
 \qquad k\ge0.
\]
The number \(N\) of observations is a stopping time for
\((\mathcal D_k)_{k\ge0}\), and the output \(\widehat X_1\) is
\(\mathcal D_N\)-measurable. On \(\{N>k\}\), the next observation
time \(t_{k+1}\in[0,1]\) is \(\mathcal D_k\)-measurable.
For forward adaptive algorithms, we also require \(t_{k+1}>t_k\)
almost surely on this event.
We call an algorithm \emph{retrospective} if
\(\Pp(t_{k+1}<t_k\text{ for some }1\le k<N)>0\).

We write \(\ind_E\) for the indicator of an event \(E\) and set
\[
 u\vee v=\max\{u,v\},\qquad u\wedge v=\min\{u,v\},\qquad
 v_+=v\vee0,\qquad v_-=(-v)\vee0.
\]
For positive sequences \((a_n)\) and \((b_n)\), we write
\(a_n\asymp b_n\) if
\(cb_n\le a_n\le Cb_n\) for all sufficiently large \(n\),
with some constants \(c,C>0\).
Unless otherwise stated, \(c\) and \(C\) denote positive
constants that may depend on \(x_0,b,\nu\) and may change
from line to line. They are independent of the observation
budget and the discretization parameters.
\subsection{A splitting scheme on an equidistant grid}
\label{sec:equidistant}

We split the drift in \eqref{eq:sde} as \(d-bx=1+(d-1-bx)\).
For a step of length \(\Delta>0\) with Brownian increment \(w\),
the Milstein update for
\[
 \mathrm d\widetilde X_t
 =\mathrm dt+2\sqrt{\widetilde X_t}\,\mathrm dW_t
\]
is \(x+\Delta+2\sqrt{x}\,w+(w^2-\Delta)=(\sqrt{x}+w)^2\)
for \(x>0\). We extend this update to \(x=0\) by continuity.
We then solve \(\dot y=d-1-by\) exactly over the same step
and take the positive part. This gives the one-step map
\begin{equation}\label{eq:onestep}
 \mathcal S_\Delta(x,w)
 =\Big[q_\Delta(\sqrt{x}+w)^2+(d-1)\gamma_\Delta\Big]_+,
 \qquad x\ge0,\quad w\in\R,
\end{equation}
where \(q_t=\ee^{-bt}\) and \(\gamma_t=(1-q_t)/b\).
For \(\nu\ge1/2\), we have \(d\ge1\), so the positive part
is redundant.

For \(n\ge2\), set \(h=1/n\) and \(t_k=kh\), \(0\le k\le n\).
On this grid we use the recursion
\begin{equation}\label{eqapp:scheme}
 Y_0=x_0,\qquad
 Y_{k+1}=\mathcal S_h(Y_k,W_{t_{k+1}}-W_{t_k}),
 \qquad 0\le k<n.
\end{equation}

\begin{proposition}\label{eqapp:prop-upper}
For \(\nu\ge1/2\) and \(n\ge2\), the approximation
\(Y_n\) in \eqref{eqapp:scheme} satisfies
\[
 \E|X_1-Y_n|\le C
 \begin{cases}
  n^{-\nu},    &1/2\le\nu<1,\\
  n^{-1}\log n,&\nu=1,\\
  n^{-1},      &\nu>1.
 \end{cases}
\]
\end{proposition}

At \(\nu=1\), the logarithmic factor is unavoidable on this grid.

\begin{proposition}\label{eqapp:prop-lower}
If \(\nu=1\), then \(\eqe\ge c\,n^{-1}\log n\) for all \(n\ge2\).
\end{proposition}

We prove Propositions~\ref{eqapp:prop-upper} and~\ref{eqapp:prop-lower}
in Appendix~\ref{eqapp:sec}. Together with the bounds recalled in
Section~\ref{sec:intro}, they establish the equidistant part of
Theorem~\ref{thm:main}.

The proof of Proposition~\ref{eqapp:prop-upper} yields
\[
 \E|X_1-Y_n|
 \le C\left(h+h^\nu+h\int_1^{1/h}u^{-\nu}\,\mathrm du\right).
\]
At \(\nu=1\), the integral equals \(\log n\).
For the matching lower bound, we measure the sensitivity of
\(X_1\) to the unobserved Brownian bridges on \([1/2,1]\)
by \(K(\sqrt X)\) in \eqref{eqapp:weight}.
Time reversal and a stochastic time change yield
\(\Pp(K(\sqrt X)\ge u)\ge c/u\) for all sufficiently large \(u\).
For levels up to a suitable power of \(n\), we transfer this
bound to the solution driven by the linear interpolation of \(W\)
on \([1/2,1]\). Summing over geometrically spaced levels yields
the same logarithmic factor.

\section{Lower error bounds for forward adaptive algorithms}
\label{sec:lower}
To bound the error of forward algorithms from below, we
resample unobserved Brownian bridges at joint returns to zero.
We first estimate the resulting separation and the time to hit zero.

\begin{lemma}\label{lem:bridge}
Fix \(0<\nu<1\). Let \(X\) and \(\widetilde X\) be CIR solutions
started at zero. Suppose their Brownian drivers on \([0,\eta]\)
are conditionally independent given their common endpoint.
Then, for all sufficiently small \(\eta>0\),
\begin{equation}\label{eq:three_bridge}
 \E|X_\eta-\widetilde X_\eta|\ge c\eta.
\end{equation}
If \(\tau_0^{(z)}\) is the first hitting time of zero for a CIR
diffusion started at \(z>0\), then
\begin{equation}\label{eq:three_zero_time}
 \E(1\wedge\tau_0^{(z)})\le Cz^{1-\nu},\qquad
 \Pp(\tau_0^{(x_0)}\le1/4)>0.
\end{equation}
\end{lemma}

\begin{proof}
By Brownian scaling, \(X_{\eta t}/\eta\) and
\(\widetilde X_{\eta t}/\eta\), \(0\le t\le1\), solve
\eqref{eq:sde} from zero with \(b\) replaced by \(b\eta\).
Their drivers remain independent given the common endpoint.
Since \(d=2\nu\in(0,2)\), \eqref{eq:three_bridge} follows from
\cite[Lemma~4.11]{HJ19} with \(r=0\) and \(\beta=b\eta\in[0,b]\).

Let \(S\) be a squared Bessel process of dimension \(d\) started
at \(z>0\). Its first hitting time of zero has the law of
\(z/(2H_\lambda)\), where \(\lambda=1-\nu\) and
\(H_\lambda\sim{\rm Gamma}(\lambda,1)\)
\cite[proof of Lemma~2.7]{HJ19}. With \(v(t)=(\ee^{bt}-1)/b\),
the process \((\ee^{-bt}S_{v(t)})_{t\ge0}\) is a CIR diffusion
started at \(z\). Hence
\[
 \Pp(\tau_0^{(z)}>t)=\Pp\left(H_\lambda<\frac{z}{2v(t)}\right)<1,
 \qquad t>0.
\]
Since \(v(t)\ge t\) and \(0<\lambda<1\),
\[
 \E(1\wedge\tau_0^{(z)})=\int_0^1\Pp(\tau_0^{(z)}>t)\,\mathrm dt
 \le Cz^\lambda\int_0^1t^{-\lambda}\,\mathrm dt\le Cz^\lambda. \qedhere
\]
\end{proof}

Tanaka \cite[Proposition~3.4]{T26} constructs
Brownian bridges from joint zeros of two auxiliary CIR
processes to the next observation time on an augmented grid.
In the proof of Proposition~\ref{prop:lower}, we fix the
bridge length \(\eta\) and count the intervals skipped by
the algorithm.

\begin{proposition}\label{prop:lower}
For \(0<\nu<1/2\), there exists \(c>0\) such that for all \(n\ge1\),
every forward adaptive algorithm with \(\E N\le n\), possibly using an independent random seed, satisfies
\[
 \E|X_1-\widehat X_1|\ge c\,n^{-\nu/(1-\nu)}.
\]
\end{proposition}

\begin{proof}
\textbf{Step 1. Coupling at returns to zero.}
Run the algorithm twice with the same seed \(\xi\).
Let \(X,X'\) solve \eqref{eq:sde} with drivers \(W^1,W^2\), respectively.
For \(j=1,2\), write \(t_k^j,N^j,\widehat X_1^{(j)}\) for the observation times,
their number and the output of run \(j\). The drivers
\(W^1,W^2\) coincide until the first zero \(\tau(1)\) of the common
CIR solution. By \eqref{eq:three_zero_time}, the event
\(I=\{\tau(1)\le1/4\}\) has probability \(\pi>0\).
On \(I^c\) the drivers remain identical. On \(I\) we perform
\(m=\lfloor a\eta^{-\lambda}\rfloor\) trials, extending the drivers
beyond time \(1\) if necessary. Here \(\lambda=1-\nu\), and we
choose \(a>0\) and \(0<\eta<1/4\) below.

Trial \(i\) starts at \(\tau(i)\) with identical observation records
and \(X_{\tau(i)}=X'_{\tau(i)}=0\). The number of observations
through \(\tau(i)\) and the next scheduled time are
\[
 k_i=\#\{1\le k\le N:t_k\le\tau(i)\},\qquad
 q_i=\begin{cases}
 t_{k_i+1},&k_i<N,\\
 \infty,&k_i=N.
 \end{cases}
\]
If \(k_i=\infty\), we use common noise thereafter.
A split occurs when we use separate bridges, precisely on
\[
 B_i=I\cap\{k_i<\infty,\ \tau(i)\le1/2,\ q_i>\bar\tau(i)\},
 \qquad \bar\tau(i)=\tau(i)+\eta.
\]
We draw \(\Delta W_i\sim\mathcal N(0,\eta)\) and two centered Brownian bridges
\(\beta_i^1,\beta_i^2\) on \([0,\eta]\) independently of one another
and of the past. For \(j=1,2\), set
\[
 W^j_{\tau(i)+u}-W^j_{\tau(i)}
 =\frac{u}{\eta}\Delta W_i+
 \begin{cases}
 \beta_{i,u}^j,&\text{on }B_i,\\
 \beta_{i,u}^1,&\text{on }B_i^c,
 \end{cases}
 \qquad 0\le u\le\eta.
\]
From \(\bar\tau(i)\) we use fresh common increments until the larger
solution hits zero. By comparison,
\[
 \tau(i+1)=\inf\{t\ge \bar\tau(i):X_t\vee X'_t=0\},
 \qquad X_{\tau(i+1)}=X'_{\tau(i+1)}=0.
\]
We use common noise after the last trial. Since \(q_i>\bar\tau(i)\) on
\(B_i\) and \(W^1_{\bar\tau(i)}=W^2_{\bar\tau(i)}\), induction gives
\[
 N^1=N^2,\qquad
 (t_k^1,W^1_{t_k^1})=(t_k^2,W^2_{t_k^2})\quad(1\le k\le N^1),
 \qquad \widehat X_1^{(1)}=\widehat X_1^{(2)}\quad\text{if }N^1<\infty.
\]

At each segment start \(\tau_s\), let \(\mathcal H_{\tau_s}\) be the
\(\sigma\)-field generated by \(\xi\), both paths and all segment
times up to \(\tau_s\).
Since the algorithm is forward,
\(B_i\in\mathcal H_{\tau(i)}\).
Conditional on the past, each trial driver is Brownian
by \cite[Lemma~4.2]{HJ19}.
The subsequent wait is an a.s. finite stopping time for
the fresh common increments, since the larger initial
state is known.
Applying \cite[Lemma~3.3]{HJ19} successively to each marginal
yields a Brownian motion \(W^j\) independent of \(\xi\)
and the corresponding strong solution.
Hence
\[
 \E N(W^j,\xi)\le n,\qquad \Pp(N(W^j,\xi)<\infty)=1.
\]

\smallskip\noindent\textbf{Step 2. Counting the splits.}
Put \(L_i=\tau(i+1)-\tau(i)\) and \(Z_i=X_{\bar\tau(i)}\vee X'_{\bar\tau(i)}\).
Given \(\mathcal H_{\bar\tau(i)}\), \(\tau(i+1)-\bar\tau(i)\) has the law of
\(\tau_0^{(Z_i)}\), with \(\tau_0^{(0)}=0\). By
\eqref{eq:three_zero_time}, Jensen's inequality and
\(d\gamma_\eta\le d\eta\),
\begin{align}
 &\E[1\wedge(\tau(i+1)-\bar\tau(i))\mid\mathcal H_{\bar\tau(i)}]
    \le CZ_i^\lambda,\notag\\
 &\E[Z_i^\lambda\mid\mathcal H_{\tau(i)}]
    \le\big(\E[X_{\bar\tau(i)}+X'_{\bar\tau(i)}\mid\mathcal H_{\tau(i)}]\big)^\lambda
      \le(2d\eta)^\lambda.\label{eq:renew}
\end{align}
Since \(L_i=\eta+(\tau(i+1)-\bar\tau(i))\), the tower property gives
\(\E[1\wedge L_i\mid\mathcal H_{\tau(i)}]
\le\eta+C(2d\eta)^\lambda\le C_1\eta^\lambda\).
Choose \(a\le1/(8C_1)\). On \(I\), the conditional Markov inequality
yields
\[
 \Pp\left(\sum_{i=1}^m(1\wedge L_i)\le1/4
          \,\middle|\,\mathcal H_{\tau(1)}\right)
 \ge 1-4mC_1\eta^\lambda\ge1/2.
\]
On this event no \(L_i\) is truncated, so all \(m\) trials start
by time \(1/2\). Each such trial without a split accounts for an
observation in \((\tau(i),\bar\tau(i)]\). Since these intervals are disjoint,
the number of splits \(M=\sum_{i=1}^m\ind_{B_i}\) satisfies
\begin{equation}\label{eq:count}
 \E M\ge\pi m/2-\E N\ge\pi m/2-n.
\end{equation}
Taking \(\eta=(a\pi/(16n))^{1/\lambda}\) gives
\(\E M\ge c\eta^{-\lambda}\) for all sufficiently large \(n\).

\smallskip\noindent\textbf{Step 3. Separation at time one.}
Let \(D_t=|X_t-X'_t|\) and \(E_i=B_i\cap\{\tau(i+1)>1\}\).
On \(B_i\), comparison ensures that the solutions remain ordered
on \([\bar\tau(i),\tau(i+1)]\). Since \(D_{\tau(i+1)}=0\), It\^o's
formula for \(\ee^{bt}D_t\) gives
\[
 \ind_{\{\tau(i+1)>1\}}\ee^b D_1
 =\ee^{b\bar\tau(i)}D_{\bar\tau(i)}
 +2\int_{\bar\tau(i)}^{1\wedge\tau(i+1)}\ee^{bt}
   |\sqrt{X_t}-\sqrt{X'_t}|\,\mathrm dW^1_t.
\]
Since \(\E\int_0^1(X_t+X'_t)\,\mathrm dt<\infty\), the integral has
conditional mean zero given \(\mathcal H_{\bar\tau(i)}\).
Using \(B_i\in\mathcal H_{\tau(i)}\) and \eqref{eq:three_bridge},
we obtain
\begin{equation}\label{eq:stop}
 \ee^b\E[\ind_{E_i}D_1]
 =\E[\ind_{B_i}\ee^{b\bar\tau(i)}\E[D_{\bar\tau(i)}\mid\mathcal H_{\tau(i)}]]
 \ge c\eta\,\Pp(B_i).
\end{equation}
For \(i<j\), \(B_j\) implies \(\tau(i+1)\le\tau(j)\le1/2\), so the
events \(E_i\) are disjoint. The triangle inequality for the common
output and \eqref{eq:count}--\eqref{eq:stop} give, for large \(n\),
\[
 2\E|X_1-\widehat X_1|\ge\E D_1\ge\sum_{i=1}^m\E[\ind_{E_i}D_1]
 \ge c\eta\,\E M\ge c\eta^{1-\lambda}\asymp n^{-\nu/(1-\nu)}.
\]
By monotonicity in \(n\), the bound holds for all \(n\ge1\)
after decreasing \(c\).
\end{proof}

The lower bound in \cite[Section~4 and Corollary~14(i)]{HHM19}
holds for all \(b,\nu>0\) and any observation order.
For almost every fixed seed, apply this bound with budget
\(\max\{1,\lceil m\rceil\}\le1+m\), where \(m=\E[N\mid\xi]\)
(add an unused query if \(m=0\)). Independence and Jensen's inequality give
\begin{equation}\label{eq:random-lower}
 \E|X_1-\widehat X_1|
 \ge c\,\E\left[\frac{1}{1+\E[N\mid\xi]}\right]
 \ge\frac{c}{1+\E N}.
\end{equation}
Together with Proposition~\ref{prop:lower}, this proves
the forward lower bounds in Theorem~\ref{thm:main}.

\section{Upper error bounds for forward adaptive algorithms}
\label{sec:square}
We construct forward schemes that attain these bounds,
starting with \(\nu\ne1/2\).
Fix \(0<h\le1\wedge(16b)^{-1}\) and set
\((t_0,Y_0)=(0,x_0)\). For \(t_k<1\), we choose \(t_{k+1}\),
observe \(W_{t_{k+1}}\) and apply \eqref{eq:onestep} as follows.
\begin{equation}\label{eq:square}
 \begin{split}
  \Delta_k
    &= (1-t_k)\wedge h\wedge h\sqrt{Y_k+h^2},
    \qquad t_{k+1}=t_k+\Delta_k,\\
  Y_{k+1}
    &= \mathcal S_{\Delta_k}\bigl(Y_k,W_{t_{k+1}}-W_{t_k}\bigr).
 \end{split}
\end{equation}%
The algorithm stops at the first index \(N\) such that \(t_N=1\)
and returns \(Y_N\).

For \(0<d<1\), taking the positive part in \eqref{eq:onestep}
increases the conditional mean of the update. To bound the accumulated
bias, we estimate the time the chain spends near zero. Since the steps
are shorter there, this estimate also controls \(\E N\).
Set \(K_h=1\vee h^{2\nu-1}\).

\begin{proposition}\label{prop:square}
Fix \(x_0,b,\nu>0\) with \(\nu\ne1/2\).
There exists \(C>0\) such that for all sufficiently small \(h>0\)
the scheme \eqref{eq:square} satisfies
\begin{equation}\label{eq:boundsS}
 \E N\le C h^{-1}K_h,\qquad
 \E|X_1-Y_N|\le C hK_h .
\end{equation}
\end{proposition}

For \(0<\nu<1/2\), \eqref{eq:boundsS} gives
\[
 \E N\le C h^{-2(1-\nu)},\qquad
 \E|X_1-Y_N|\le C h^{2\nu}.
\]
Taking \(h=(C/n)^{1/(2(1-\nu))}\) yields \(\E N\le n\) and
\(\E|X_1-Y_N|=O(n^{-\nu/(1-\nu)})\). For \(\nu>1/2\), taking
\(h=C/n\) yields \(\E N\le n\) and \(\E|X_1-Y_N|=O(n^{-1})\).
Both choices are valid for all sufficiently large \(n\).

\subsection{Occupation of the numerical chain}\label{sec:occ}

We prove the bound on \(\E N\) in \eqref{eq:boundsS} by estimating
the time the numerical chain spends near zero. We write \(\E_k\) and \(\Pp_k\) for
expectation and probability conditional on
\(\mathcal F_{t_k}\vee\sigma(\xi)\), and set
\(\|Z\|_{p,k}=(\E_k|Z|^p)^{1/p}\).

For a single step, write \(x=Y_k\) and set
\[
 q=q_{\Delta_k},\qquad \gamma=\gamma_{\Delta_k},\qquad
 a=\gamma/q,\qquad m=(d-1)(a-\Delta_k),\qquad
 G_k=\frac{W_{t_{k+1}}-W_{t_k}}{\sqrt{\Delta_k}}.
\]
Then \(|m|\le C\Delta_k^2\) and \(Y_{k+1}=qP_+\), where
\[
 P=x+D,\qquad
 D=2\sqrt{x\Delta_k}\,G_k+\Delta_k(G_k^2+d-1)+m.
\]
Since \(G_k\) is conditionally standard normal, expansion gives
\begin{equation}\label{eq:rawmom}
 \begin{aligned}
  \E_k D&=d\Delta_k+m,
  &\qquad \E_k D^2&=4x\Delta_k+O(\Delta_k^2),\\
  |\E_k D^3|&\le C(x\Delta_k^2+\Delta_k^3),
  &\qquad \E_k D^4&\le C(x^2\Delta_k^2+\Delta_k^4).
 \end{aligned}
\end{equation}
In particular, the term \((2\sqrt{x\Delta_k}\,G_k)^3\) in the third
moment has conditional expectation zero. Since \((P_+)^2\le P^2\),
\eqref{eq:rawmom} yields
\[
 \E_k(1+Y_{k+1}^2)\le(1+C\Delta_k)(1+x^2).
\]
Choose \(\lambda>C+1\) and multiply this inequality by
\(\ee^{-\lambda t_{k+1}}\). Since
\(1-(1+C\Delta_k)\ee^{-\lambda\Delta_k}\ge c\Delta_k\),
the weighted estimate telescopes. Every nonfinal step has length
at least \(h^2\), so the number of terms has a deterministic bound.
Using \(t_N=1\), we obtain
\begin{equation}\label{eq:sqmom}
 \E(1+Y_N^2)+\E\sum_{k<N}\Delta_k(1+Y_k^2)\le C.
\end{equation}
Weighting each visit by its duration \(\Delta_k\), we claim that
\begin{equation}\label{eq:sums}
 \E\sum_{k<N}\frac{\Delta_k}{\sqrt{Y_k+h^2}}\le CK_h.
\end{equation}

Suppose first that \(d>1\). Applying conditional Jensen's inequality
to the convex function \(u\mapsto\sqrt{qu^2+(d-1)\gamma}\) and
rationalizing the difference, we obtain
\[
 \begin{aligned}
  \E_k\sqrt{Y_{k+1}}-\sqrt{x}
  \ge (\sqrt q-1)\sqrt{x}
     +\frac{(d-1)\gamma}
            {\sqrt{qx+(d-1)\gamma}+\sqrt{qx}}\ge -C\Delta_k\sqrt{x}
     +\frac{c\Delta_k}{\sqrt{x+\Delta_k}}.
 \end{aligned}
\]
Summing over \(k<N\) and using \eqref{eq:sqmom} gives
\[
 \E\sum_{k<N}\frac{\Delta_k}{\sqrt{Y_k+\Delta_k}}\le C.
\]
Since \(\Delta_k\le h\sqrt{x+h^2}\le x+h^2\), we have
\(x+\Delta_k\le 2(x+h^2)\). This proves \eqref{eq:sums} for \(d>1\).

Now suppose that \(0<d<1\). We first estimate the time spent in
\([0,r]\). Set \(\alpha=1-\nu\) and \(\beta=1/2-\nu\). For
\(L_0h^2\le r\le1\), let
\[
 s=x+r,\qquad U_r(x)=s^\alpha-Bhs^\beta,
\]
where \(B\ge1\) and \(L_0\ge4B^2\) will be chosen below. 

Since \(Bh/\sqrt r\le1/2\), the function \(U_r\) is nonnegative
and increasing on \([0,\infty)\). Moreover,
\(u\mapsto u^\alpha-Bhu^\beta\) attains its maximum on \([0,r]\)
at \(r\), since its only positive critical point is a minimum and
\(r^\alpha-Bhr^\beta>0\). Hence
\[
 U_r(P_+)\ge \bigl((P+r)_+\bigr)^\alpha-Bh\bigl((P+r)_+\bigr)^\beta.
\]
For \(w\in\{\alpha,\beta\}\), the remainder in the cubic Taylor
expansion of \(\bigl((1+v)_+\bigr)^w\) at zero is bounded by \(C|v|^4\)
for all \(v\in\mathbb R\). This follows from Taylor's formula for
\(|v|\le1/2\) and a polynomial bound for \(|v|>1/2\). Taking
\(v=D/s\) and using \eqref{eq:rawmom} together with
\(\Delta_k\le h\sqrt{s}\le s\), we obtain
\[
 \E_k U_r(P_+)-U_r(x)\ge\Delta_k(I_1-I_2-I_3),
\]
where
\[
 \begin{aligned}
  I_1&=d\,U_r'(x)+2x\,U_r''(x),\\
  I_2&=C\Delta_k s^{-1-\nu}(1+Bh/\sqrt{s}),
  & I_3&=C\Delta_k s^{-\nu}.
 \end{aligned}
\]
Since \(\Delta_k\le s\) and \(r\le1\), we have
\(I_3\le Cs^{1-\nu}\le C(1+x)\). To control \(I_2\), differentiate
the two powers in \(U_r\). We find
\begin{equation}\label{eq:L_0U_r}
 I_1=\alpha d r s^{-1-\nu}
     +Bh\beta(x-dr)s^{-3/2-\nu}=:I_{11}+I_{12}.
\end{equation}
The bounds \(\Delta_k\le h\sqrt{s}\) and \(Bh/\sqrt{s}\le1/2\)
give \(I_2\le C_1 h s^{-1/2-\nu}\), with \(C_1\) independent of
\(B,L_0,h,r\).

If \(x\ge2r\), then \(x-dr\ge s/3\), so
$
 I_{12}\ge \tfrac{\beta B}{3}\,h\,s^{-1/2-\nu}.
$
Choose \(B\ge1\) so that \(\beta B\ge3C_1\). Then
\(I_{12}-I_2\ge0\), and hence \(I_1-I_2\ge I_{11}\).

If \(x<2r\), then \(s<3r\) and
\[
 I_{11}\ge\frac{\alpha d}{3}s^{-\nu},\qquad
 I_2+|I_{12}|\le(C_1+\beta B)h s^{-1/2-\nu}.
\]
With \(B\) fixed, choose \(L_0\ge4B^2\) such that
$
 (C_1+\beta B)/\sqrt{L_0}\le\alpha d/6,
$
and take \(h\le L_0^{-1/2}\). Since \(s\ge L_0h^2\), it follows
that \(I_2+|I_{12}|\le I_{11}/2\). Thus
\(I_1-I_2\ge I_{11}/2\). Combining the two cases gives
\[
 I_1-I_2\ge \tfrac12\alpha d r s^{-1-\nu}.
\]

It remains to pass from \(P_+\) to \(Y_{k+1}=qP_+\).
For \(z\ge0\), the bound \(0\le U_r'(z)\le\alpha(z+r)^{-\nu}\)
gives \(U_r(qz)-U_r(z)\ge-C\Delta_k z^\alpha\).
Since \(\E_k(P_+)^\alpha\le C(1+x^2)\), we conclude that
\begin{equation}\label{eq:sum_U_r}
 \E_k U_r(Y_{k+1})-U_r(x)
 \ge c\Delta_k r(x+r)^{-1-\nu}-C\Delta_k(1+x^2).
\end{equation}
Summing \eqref{eq:sum_U_r} over \(k<N\) and using \eqref{eq:sqmom} and
\(0\le U_r(z)\le C(1+z^2)\), we obtain
\[
 \E\sum_{k<N}\Delta_k r(Y_k+r)^{-1-\nu}\le C.
\]
On \(\{Y_k\le r\}\), we have
\(r(Y_k+r)^{-1-\nu}\ge 2^{-1-\nu}r^{-\nu}\). Therefore
\[
 A(r):=\E\sum_{k<N}\Delta_k\ind_{\{Y_k\le r\}}
 \le Cr^\nu,\qquad L_0h^2\le r\le1.
\]
For \(h^2\le r<L_0h^2\), monotonicity gives
\(A(r)\le A(L_0h^2)\le C(L_0h^2)^\nu\le C L_0^\nu r^\nu\).
Thus the same bound holds throughout \(h^2\le r\le1\).

Let \(r_j=2^jh^2\) for \(j\ge0\). Splitting the sum according to
the value of \(Y_k\), we obtain
\[
 \begin{aligned}
  \E\sum_{k<N}\frac{\Delta_k}{\sqrt{Y_k+h^2}}
  &=\E\sum_{k<N}
    \frac{\Delta_k\ind_{\{Y_k\le h^2\}}}{\sqrt{Y_k+h^2}}+\sum_{\substack{j\ge0\\r_j<1}}
    \E\sum_{k<N}
    \frac{\Delta_k\ind_{\{r_j<Y_k\le r_{j+1}\wedge1\}}}
         {\sqrt{Y_k+h^2}}\\
  &\quad+\E\sum_{k<N}
    \frac{\Delta_k\ind_{\{Y_k>1\}}}{\sqrt{Y_k+h^2}}\\
  &\le 1+Ch^{2\nu-1}
       \left(1+\sum_{j=0}^{\infty}2^{j(\nu-1/2)}\right)
   \le Ch^{2\nu-1}=CK_h.
 \end{aligned}
\]
Here the contribution from \(Y_k>1\) is at most one because
\(\sum_{k<N}\Delta_k=1\), and the series converges since
\(\nu<1/2\). This proves \eqref{eq:sums} for \(0<d<1\).

Summing over the nonfinal steps, adding one for the final step,
and applying \eqref{eq:sums}, we obtain
\[
 \E N
 \le 1+\frac1h\left(1+
       \E\sum_{k<N}\frac{\Delta_k}{\sqrt{Y_k+h^2}}\right)
 \le Ch^{-1}K_h.
\]

\subsection{Local error and conditional bias}

At time \(t_k\), let \(Z_u\), \(0\le u\le\Delta_k\), be the exact
solution started from \(Z_0=x=Y_k\) and driven by the Brownian
increments \(W_{t_k+u}-W_{t_k}\). Write
\(w=W_{t_{k+1}}-W_{t_k}=\sqrt{\Delta_k}\,G_k\). The local error is
\(\delta=Y_{k+1}-Z_{\Delta_k}\). We show that, for every fixed
\(1\le p<\infty\),
\begin{equation}\label{eq:defect}
 \|\delta\|_{p,k}\le C_pL,\qquad
 L=\Delta_k^{3/2}
   \bigl(1+x+(x\vee\Delta_k)^{-1/2}\bigr),
\end{equation}
where \(C_p\) is independent of \(k,h,x,\Delta_k\).

We compare \(Y_{k+1}=\mathcal S_{\Delta_k}(x,w)\)
with one step of the truncated Milstein scheme of Hefter and
Herzwurm~\cite{HH18}, given by
\[
 \Theta_k=
 \Bigl[
  \underbrace{\bigl(\sqrt{\Delta_k}\vee
    (\sqrt{x\vee\Delta_k}+w)\bigr)^2}_{S_{\rm tr}}
  +(d-1-bx)\Delta_k
 \Bigr]_{+}.
\]
Replacing \(S_{\rm tr}\) by \(S=(\sqrt{x}+w)^2\) yields the
auxiliary update
\[
 \Phi_k=\bigl[S+(d-1-bx)\Delta_k\bigr]_{+}.
\]
Adding and subtracting these two updates gives
\[
 \delta
 =\underbrace{\Theta_k-Z_{\Delta_k}}_{J_1}
  +\underbrace{\Phi_k-\Theta_k}_{J_2}
  +\underbrace{Y_{k+1}-\Phi_k}_{J_3}.
\]
By the conditional \(L^p\) triangle inequality,
\begin{equation}\label{eq:localerror}
 \|\delta\|_{p,k}
 \le \|J_1\|_{p,k}+\|J_2\|_{p,k}+\|J_3\|_{p,k}.
\end{equation}

For \(J_1\), both \(x\) and \(\Delta_k\) are known at time \(t_k\),
and the Brownian motion after \(t_k\), shifted by \(W_{t_k}\), is
independent of the past and the seed. We may therefore apply the
local error estimate of Hefter and Herzwurm
\cite[Theorem~3, condition~(A2)]{HH18} conditionally to obtain
\begin{equation}\label{eq:J1}
 \|J_1\|_{p,k}
 =\|\Theta_k-Z_{\Delta_k}\|_{p,k}
 \le C_pL.
\end{equation}

For \(J_2\), the positive-part map is \(1\)-Lipschitz, so
\[
 \|J_2\|_{p,k}\le\|S-S_{\rm tr}\|_{p,k}.
\]
If \(x\le4\Delta_k\), then \(S+S_{\rm tr}\le C\Delta_k(1+G_k^2)\),
and hence \(\|S-S_{\rm tr}\|_{p,k}\le C_p\Delta_k\).
If \(x>4\Delta_k\), then \(x\vee\Delta_k=x\), and the two squares
agree outside the event
\[
 A=\{\sqrt{x}+w<\sqrt{\Delta_k}\}
 \subseteq\left\{G_k\le-\tfrac12\sqrt{x/\Delta_k}\right\}.
\]
On \(A\), we have \(S_{\rm tr}=\Delta_k\). Conditional
Cauchy--Schwarz and the Gaussian tail bound give
\[
 \begin{aligned}
  \|S-S_{\rm tr}\|_{p,k}
  &\le \|(S+\Delta_k)\ind_A\|_{p,k}\le \|S+\Delta_k\|_{2p,k}\,\Pp_k(A)^{1/(2p)}\\
  &\le C_p(x+\Delta_k)\ee^{-c_p x/\Delta_k}
   \le C_p\Delta_k^{3/2}x^{-1/2}.
 \end{aligned}
\]
The last inequality follows by setting \(u=x/\Delta_k\) and using
the boundedness of \((1+u)\sqrt{u}\,\ee^{-c_pu}\) for \(u\ge4\).
In the first range, \(x\vee\Delta_k\le4\Delta_k\). Thus the two
bounds give
\begin{equation}\label{eq:J2}
 \|J_2\|_{p,k}
 \le C_p\frac{\Delta_k^{3/2}}{\sqrt{x\vee\Delta_k}}
 \le C_pL.
\end{equation}

For \(J_3\), recall that \(Y_{k+1}=[qS+(d-1)\gamma]_{+}\), where
\(q=\ee^{-b\Delta_k}\) and \(\gamma=(1-q)/b\). Before taking
positive parts, the difference between the two updates is
\[
 \begin{aligned}
  qS+(d-1)\gamma-\bigl[S+(d-1-bx)\Delta_k\bigr]
  &=(q-1+b\Delta_k)x\\
  &\quad +(q-1)\bigl(2\sqrt{x\Delta_k}\,G_k+\Delta_k G_k^2\bigr)\\
  &\quad +(d-1)(\gamma-\Delta_k).
 \end{aligned}
\]
Taylor expansion gives
\[
 |q-1|\le C\Delta_k,\qquad
 |q-1+b\Delta_k|+|\gamma-\Delta_k|\le C\Delta_k^2.
\]
Using the \(1\)-Lipschitz property again and taking conditional
\(L^p\) norms, we obtain
\begin{equation}\label{eq:J3}
 \begin{aligned}
  \|J_3\|_{p,k}
  &\le |q-1+b\Delta_k|x+|d-1|\,|\gamma-\Delta_k|\\
  &\quad+|q-1|\bigl(2\sqrt{x\Delta_k}\,\|G_k\|_{p,k}
                     +\Delta_k\|G_k^2\|_{p,k}\bigr)\\
  &\le C_p\bigl((1+x)\Delta_k^2+\sqrt{x}\,\Delta_k^{3/2}\bigr)
   \le C_pL,
 \end{aligned}
\end{equation}
since \(\Delta_k\le1\) and \(\sqrt{x}\le1+x\). Substituting
\eqref{eq:J1}--\eqref{eq:J3} into \eqref{eq:localerror} proves
\eqref{eq:defect}.

We next estimate the conditional bias. Recall that
\(a=\gamma/q\), \(P=S+(d-1)a\), and \(Y_{k+1}=qP_+\).
Since \(P_+=P+P_-\), we have
\[
 \E_k Y_{k+1}
 =q(x+\Delta_k)+(d-1)\gamma+q\E_k P_-.
\]
Subtracting the exact conditional mean
\(\E_k Z_{\Delta_k}=qx+d\gamma\) gives the identity in
\begin{equation}\label{eq:bias}
 \E_k\delta=q\Delta_k-\gamma+q\E_k P_-,
 \qquad
 |\E_k\delta|
 \le C\left(\Delta_k^2+\frac{\Delta_k^2}{x+\Delta_k}\right).
\end{equation}
To prove the bound, first note that \(P_-=0\) for \(d\ge1\).
For \(0<d<1\), we have
\[
 P_-\le(1-d)a\,\ind_{\{P<0\}},\qquad
 \{P<0\}
 =\{|\sqrt{x}+w|<\sqrt{(1-d)a}\}.
\]
Since \(a\le C\Delta_k\), the event on the right implies
\(G_k\le C-\sqrt{x/\Delta_k}\). The Gaussian tail bound therefore
gives
\[
 \E_k P_-
 \le (1-d)a\,\Pp_k(P<0)
 \le C\Delta_k\ee^{-c x/\Delta_k}.
\]
Now \(|q\Delta_k-\gamma|\le C\Delta_k^2\) and
\(\ee^{-cu}\le C/(1+u)\) for \(u\ge0\). Taking \(u=x/\Delta_k\)
yields the bound in \eqref{eq:bias}.

We also need the probability that a single step reduces the
numerical state by more than half. We claim that
\begin{equation}\label{eq:ylow}
 \Pp_k(Y_{k+1}<x/2)\le C\ee^{-c x/\Delta_k}.
\end{equation}
Indeed, \(b\Delta_k\le1/16\) gives \(q\ge15/16\), and
\(\gamma\le\Delta_k\). On \(\{|w|\le\sqrt{x}/8\}\), it follows that
\[
 q(\sqrt{x}+w)^2+(d-1)\gamma
 \ge \frac{15}{16}\left(\frac78\right)^2x-\Delta_k
 \ge \frac23x-\Delta_k.
\]
Thus, for \(x\ge6\Delta_k\),
$
 \Pp_k(Y_{k+1}<x/2)
 \le \Pp_k(|w|>\sqrt{x}/8)
 \le 2\ee^{-x/(128\Delta_k)}.
$
For \(x<6\Delta_k\), the bound \(\Pp_k(Y_{k+1}<x/2)\le1\)
gives \eqref{eq:ylow} after increasing \(C\).

Finally, we estimate the time the exact solution spends near zero.
For \(\nu>0\), \(0<z\le1\) and \(0\le t\le1\), the inequality
\(\ind_{\{X_t\le z\}}\le\ee\,\ee^{-X_t/z}\) and the CIR Laplace
transform give
\begin{equation}\label{eq:smallstate}
 \Pp(X_t\le z)
 \le \ee\left(\frac{z}{z+2\gamma_t}\right)^\nu
      \exp\!\left(-\frac{q_t x_0}{z+2\gamma_t}\right)
 \le Cz^\nu.
\end{equation}
The last bound is uniform in \(t\), since \(q_t\ge q_1>0\),
\(x_0>0\), and \(v^{-\nu}\ee^{-q_1x_0/v}\) is bounded for \(v>0\).
By Tonelli's theorem,
\[
 \E(X_t+h^2)^{-1/2}
 =\frac12\int_0^\infty
   \frac{\Pp(X_t\le z)}{(z+h^2)^{3/2}}\,\mathrm dz.
\]
Splitting the integral at \(h^2\) and \(1\) and applying
\eqref{eq:smallstate}, we obtain, for \(\nu\ne1/2\),
\[
 \E(X_t+h^2)^{-1/2}
 \le C\left(h^{2\nu-1}
       +\int_{h^2}^1 z^{\nu-3/2}\,\mathrm dz+1\right)
 \le CK_h.
\]
For all \(\nu>0\), set
\(M_h=\E\int_0^1(X_t+h^2)^{-1/2}\,\mathrm dt\).
Integrating over \(t\in[0,1]\) yields
\begin{equation}\label{eq:occup}
 M_h\le CK_h,\qquad \nu\ne1/2.
\end{equation}

\subsection{Terminal error of the forward adaptive algorithm}

On each step we compare \(X\) with the exact solution \(Z\) started
from \(Y_k\), then account for the error in replacing \(Z_{\Delta_k}\)
by \(Y_{k+1}\). We smooth the distance \(|y-z|\) near the diagonal
on a scale that depends on both states. For \(y,z\ge0\), set
\[
 \begin{gathered}
 e=y-z,\qquad \rho=y+z+h^2,\\
 F(e,\rho)=\sqrt{e^2+h^2\rho},\qquad
 \Psi_h(y,z)=F(e,\rho)\ge|y-z|.
 \end{gathered}
\]
For \(k<N\), we have
\[
 \begin{aligned}
 &\Psi_h(X_{t_{k+1}},Y_{k+1})-\Psi_h(X_{t_k},Y_k)\\
 &=\underbrace{\Psi_h(X_{t_{k+1}},Z_{\Delta_k})-\Psi_h(X_{t_k},Y_k)}_{A_k}
  +\underbrace{\Psi_h(X_{t_{k+1}},Y_{k+1})-\Psi_h(X_{t_{k+1}},Z_{\Delta_k})}_{B_k}.
 \end{aligned}
\]
Summing over \(k<N\) and using \(t_N=1\) gives
\begin{equation}\label{eq:terminalerror}
 \E|X_1-Y_N|\le\E \Psi_h(X_1,Y_N)
 =h\sqrt{2x_0+h^2}+\E\sum_{k<N}A_k+\E\sum_{k<N}B_k.
\end{equation}

Since \(Z_0=Y_k\), \(A_k\) is the increment of \(F(e_u,\rho_u)\) over
\(0\le u\le\Delta_k\), where
\[
 e_u=X_{t_k+u}-Z_u,\qquad \rho_u=X_{t_k+u}+Z_u+h^2.
\]
The two solutions share the same Brownian increments, so
\[
 \left\{
 \begin{aligned}
 \mathrm de_u&=\underbrace{-be_u}_{\mu_e}\,\mathrm du
   +\underbrace{2(\sqrt{X_{t_k+u}}-\sqrt{Z_u})}_{\sigma_e}\,\mathrm dW_{t_k+u},\\
 \mathrm d\rho_u&=\underbrace{2d-b(\rho_u-h^2)}_{\mu_\rho}\,\mathrm du
   +\underbrace{2(\sqrt{X_{t_k+u}}+\sqrt{Z_u})}_{\sigma_\rho}\,\mathrm dW_{t_k+u}.
 \end{aligned}
 \right.
\]
At \((y,z)\), we have \(\sigma_e\sigma_\rho=4e\) and
\(F_{e\rho}=-h^2e/(2F^3)\), so the mixed term is nonpositive. Also,
\[
 \rho\sigma_e^2
 =4(y+z+h^2)(\sqrt{y}-\sqrt z)^2
 \le4e^2+4h^2(y+z)\le4F^2.
\]
Since \(\mu_e F_e\le0\), \(F_{\rho\rho}\le0\) and \(F_{ee}=h^2\rho/F^3\),
the generator of \((X_{t_k+u},Z_u)\) satisfies
\begin{equation}\label{eq:generator}
 {\cal L}_{\mathrm{sync}}\Psi_h(y,z)
 \le\mu_\rho F_\rho+\tfrac12\sigma_e^2F_{ee}
 \le(d+2)\frac{h^2}{F}
 \le\frac{Ch}{\sqrt\rho}\le\frac{Ch}{\sqrt{y+h^2}}.
\end{equation}
The first derivatives of \(\Psi_h\) are bounded and both solutions have
finite second moments. Hence the stochastic integral in It\^o's
formula has mean zero. For fixed \(h\), \(N\) has a deterministic
upper bound. Summing and using \eqref{eq:generator} and \eqref{eq:occup}
gives
\begin{equation}\label{eq:A_k}
 \E\sum_{k<N}A_k
 \le Ch\,\E\int_0^1\frac{\mathrm dt}{\sqrt{X_t+h^2}}
 =ChM_h\le ChK_h.
\end{equation}

To estimate the contribution of the jumps, we condition at \(t_k\).
Since \(\{k<N\}=\{t_k<1\}\) is known at time \(t_k\),
\[
 \E\sum_{k<N}B_k=\E\sum_{k<N}\E_k B_k
 \le\E\sum_{k<N}|\E_k B_k|.
\]
By \eqref{eq:sqmom} and \eqref{eq:sums}, it suffices to show that
\begin{equation}\label{eq:B_kbound}
 |\E_k B_k|\le Ch\Delta_k
 \left(\frac{1}{\sqrt{Y_k+h^2}}+1+Y_k^2\right).
\end{equation}
Differentiating at fixed \(y\) gives
\begin{equation}\label{eq:derivV}
 \partial_z\Psi_h=F_\rho-F_e=\frac{h^2/2-e}{F},\quad |\partial_z\Psi_h|\le3/2,\quad
 |\partial_{zz}\Psi_h|=|F_{ee}-2F_{e\rho}+F_{\rho\rho}|
 \le\frac{C}{h\sqrt\rho}.
\end{equation}
Fix \(k<N\) and write \(x=Y_k\). If \(x<h^2\), then
\eqref{eq:defect} gives \(\|\delta\|_{2,k}\le C\Delta_k\), since
\(x\vee\Delta_k\ge\Delta_k\). By the mean value theorem,
\[
 |\E_k B_k|\le\E_k|B_k|\le\tfrac32\|\delta\|_{2,k}
 \le C\Delta_k\le\frac{Ch\Delta_k}{\sqrt{x+h^2}}.
\]

Suppose now that \(x\ge h^2\), so that \(\Delta_k\le\sqrt2h\sqrt x\).
To control the derivatives of \(\Psi_h\) near zero, let \(\tau_x\) be the
first exit time of \(Z\) from \((x/2,2x)\). We claim that
\begin{equation}\label{eq:exit}
 \Pp_k(\tau_x\le\Delta_k)+\Pp_k(Y_{k+1}<x/2)\le C\ee^{-cx/\Delta_k}.
\end{equation}
By \eqref{eq:ylow}, it remains to bound the first probability.
Up to \(\Delta_k\wedge\tau_x\),
the martingale part of \(Z\) has quadratic variation at most \(8x\Delta_k\).
If \(\Delta_k/x\le1/(8(1+d))\), then
\((d+2bx)\Delta_k\le x/4\) since \(b\Delta_k\le1/16\).
Thus on \(\{\tau_x\le\Delta_k\}\),
\[
 \sup_{0\le u\le\Delta_k\wedge\tau_x}
 \left|2\int_0^u\sqrt{Z_s}\,\mathrm dW_{t_k+s}\right|
 \ge |Z_{\tau_x}-x|-(d+2bx)\Delta_k\ge x/4.
\]
The exponential martingale inequality gives
\(\Pp_k(\tau_x\le\Delta_k)\le2\ee^{-x/(256\Delta_k)}\).
For larger \(\Delta_k/x\), we have \(x/\Delta_k<8(1+d)\), so
\(1\le C\ee^{-cx/\Delta_k}\) after increasing \(C\).

Taylor's formula and \(\delta=Y_{k+1}-Z_{\Delta_k}\) give
\begin{equation}\label{eq:Bk}
 \begin{aligned}
 B_k=\partial_z\Psi_h(X_{t_{k+1}},Z_{\Delta_k})\delta+\mathcal T_k,\quad
 \mathcal T_k=\delta^2\int_0^1(1-s)
 \partial_{zz}\Psi_h(X_{t_{k+1}},Z_{\Delta_k}+s\delta)\,\mathrm ds.
 \end{aligned}
\end{equation}
If \(Z_{\Delta_k}\wedge Y_{k+1}\ge x/2\), then
\(Z_{\Delta_k}+s\delta\ge x/2\) for all \(s\in[0,1]\).
Thus \eqref{eq:derivV} gives \(|\mathcal T_k|\le C\delta^2/(h\sqrt x)\).
On the complementary event we use \(|\mathcal T_k|\le C\delta^2/h^2\).
Since \(\{Z_{\Delta_k}<x/2\}\subseteq\{\tau_x\le\Delta_k\}\),
conditional Cauchy--Schwarz, \eqref{eq:exit} and \eqref{eq:defect}
with \(p=2,4\) yield
\begin{equation}\label{eq:remainder}
 \E_k|\mathcal T_k|\le CL^2\left(\frac{1}{h\sqrt x}
          +\frac{\ee^{-cx/\Delta_k}}{h^2}\right)
 \le\frac{CL^2}{h\sqrt x},
\end{equation}
where the last step uses \(\sqrt x/h\le\sqrt2\,x/\Delta_k\).

To isolate the conditional bias in the linear term, we add and
subtract \(\partial_z\Psi_h(X_{t_k},x)\). This gives
\[
 \begin{aligned}
 \E_k[\partial_z\Psi_h(X_{t_{k+1}},Z_{\Delta_k})\delta]=\E_k[(\partial_z\Psi_h(X_{t_{k+1}},Z_{\Delta_k})-\partial_z\Psi_h(X_{t_k},x))\delta]
   +\partial_z\Psi_h(X_{t_k},x)\E_k\delta.
 \end{aligned}
\]
To estimate the first term, we view \(\partial_z\Psi_h=(h^2/2-e)F^{-1}\) as a
function of \(e,\rho\). Since \(|e|\le F\), \(h^2\le F\) and
\(h^2\rho\le F^2\), differentiation gives, for \(0\le i+j\le2\),
\[
 |\partial_e^i\partial_\rho^j F^{-1}|
 \le Ch^{2j}F^{-1-i-2j}\le\frac{C}{F^{1+i}\rho^j},\qquad
 |\partial_e^i\partial_\rho^j \partial_z\Psi_h|\le\frac{C}{F^i\rho^j}.
\]
Applying It\^o's formula to this representation along \((e_u,\rho_u)\)
gives
\[
 \mathrm d\partial_z\Psi_h(X_{t_k+u},Z_u)=a_u\,\mathrm du+c_u\,\mathrm dW_{t_k+u},
\]
where
\[
 \begin{aligned}
 a_u&=\mu_e\partial_e \partial_z\Psi_h+\mu_\rho\partial_\rho \partial_z\Psi_h
       +\tfrac12\sigma_e^2\partial_{ee}\partial_z\Psi_h
       +\sigma_e\sigma_\rho\partial_{e\rho}\partial_z\Psi_h
       +\tfrac12\sigma_\rho^2\partial_{\rho\rho}\partial_z\Psi_h,\\
 c_u&=\sigma_e\partial_e \partial_z\Psi_h+\sigma_\rho\partial_\rho \partial_z\Psi_h.
 \end{aligned}
\]
Recall that \(\rho\sigma_e^2\le4F^2\). Together with
\(|\mu_e|\le bF\), \(|\mu_\rho|\le C(1+\rho)\) and
\(|\sigma_\rho|\le C\sqrt\rho\), the derivative bounds imply
\[
 |a_u|\le C(1+\rho_u^{-1}),\qquad |c_u|\le C\rho_u^{-1/2}.
\]
Up to \(\Delta_k\wedge\tau_x\), we have \(\rho_u\ge Z_u\ge x/2\).
The conditional It\^o isometry, \(|\partial_z\Psi_h|\le3/2\) and \eqref{eq:exit} give
\[
 \begin{aligned}
 &\|\partial_z\Psi_h(X_{t_{k+1}},Z_{\Delta_k})-\partial_z\Psi_h(X_{t_k},x)\|_{2,k}\\
 &\le\|\partial_z\Psi_h(X_{t_k+(\Delta_k\wedge\tau_x)},Z_{\Delta_k\wedge\tau_x})
          -\partial_z\Psi_h(X_{t_k},x)\|_{2,k}
       +3\Pp_k(\tau_x\le\Delta_k)^{1/2}\\
 &\le C\bigl\{\Delta_k(1+x^{-1})+\sqrt{\Delta_k/x}
                  +\ee^{-cx/\Delta_k}\bigr\}
 \le C\bigl(\Delta_k+\sqrt{\Delta_k/x}\bigr),
 \end{aligned}
\]
since \(\Delta_k/x\le\sqrt2\) and \(\ee^{-cr}\le Cr^{-1/2}\) for \(r>0\).
Conditional Cauchy--Schwarz and \eqref{eq:defect} now give
\[
 \left|\E_k[(\partial_z\Psi_h(X_{t_{k+1}},Z_{\Delta_k})-\partial_z\Psi_h(X_{t_k},x))\delta]\right|
 \le CL\bigl(\Delta_k+\sqrt{\Delta_k/x}\bigr).
\]
Combining this bound with \eqref{eq:Bk}, \eqref{eq:remainder} and
\(|\partial_z\Psi_h(X_{t_k},x)|\le3/2\), we obtain
\[
 |\E_k B_k|\le C\left[
 L\bigl(\sqrt{\Delta_k/x}+\Delta_k\bigr)
 +\frac{L^2}{h\sqrt x}+|\E_k\delta|\right].
\]

For \(h^2\le x\le1\), we have \(L\le C\Delta_k^{3/2}/\sqrt x\) and
\(|\E_k\delta|\le C\Delta_k^2/x\) by \eqref{eq:defect} and \eqref{eq:bias}.
Since \(\Delta_k\le\sqrt{\Delta_k/x}\) and \(\Delta_k\le\sqrt2h\sqrt x\),
\[
 |\E_k B_k|\le C\frac{\Delta_k^2}{x}
 \left(1+\frac{\Delta_k}{h\sqrt x}\right)
 \le\frac{Ch\Delta_k}{\sqrt x}.
\]
For \(x\ge1\), the bounds \(L\le Cx\Delta_k^{3/2}\),
\(|\E_k\delta|\le C\Delta_k^2\) and \(\Delta_k\le h\le1\) give
\[
 |\E_k B_k|\le C\left(x\Delta_k^2+\frac{x^{3/2}\Delta_k^3}{h}\right)
 \le Ch\Delta_k(1+x^2).
\]
As \(x+h^2\le2x\) for \(x\ge h^2\), this proves \eqref{eq:B_kbound}.
Summing gives \(\E\sum_{k<N}B_k\le ChK_h\). Together with
\eqref{eq:A_k} and \(K_h\ge1\), this yields \(\E|X_1-Y_N|\le ChK_h\)
and completes the proof of Proposition~\ref{prop:square}.

\subsection{Reflection at the borderline index}\label{sec:half}
This section focuses on deriving error bounds for the case $\nu=1/2$. 
If we use the preceding results, integrating \eqref{eq:smallstate} yields only $M_h=O(1+|\log h|)$.
The radius $\sqrt X$ is a reflected Ornstein--Uhlenbeck
process \cite[Proposition~2.1]{HH17}. 
Hefter, Herzwurm and Ritter \cite[Corollary~21]{HHR25}
used this representation to obtain an error bound of order
\(n^{-1/2}\) for equidistant sampling.
Here it lets us express the error of
discrete reflection in terms of squared negative overshoots.

Fix $0<h\le 1$ and choose $K\ge32 \ee^{b}$. 
Here the constants may also depend on \(K\).
We consider the following forward adaptive process:
\begin{equation}\label{eq:projection}
 	\begin{aligned}
		\widehat U_{k+1}&=(\widehat U_k+\ee^{bt_k/2}(W_{t_{k+1}}-W_{t_k}))_{+}, 
		\quad \widehat U_0=\sqrt{x_0}, \quad t_{k+1}=t_k+H_k, 
		\\
		H_k&=(1-t_{k})\wedge h\wedge K^{-1}(\widehat U_k+h)^2\bigl(1+\log(1+\widehat U_k/h)\bigr)^{-1}. 
 	\end{aligned}
\end{equation}
Let $N=\inf\{k:t_k=1\}$. Since $1+\log(1+u)\le(1+u)^2$ for $u\ge0$,
each nonfinal step is at least $h^2/K$, so $N\le\lceil K/h^2\rceil$.
\begin{proposition}\label{prop:reflect}
	When $d=1$, the forward recursion \eqref{eq:projection} satisfies $\E|X_1-\ee^{-b}\widehat U_N^2|\le Ch$ and $\E N\le C/h$.
\end{proposition}
\begin{proof}
Define $(\Gamma v)(t)=v(t)-\min(0,\inf_{s\le t}v(s))$ for reflection at
zero and $\underline{t}=t_k$ for $t_k\le t<t_{k+1}$.
Let
\[
 	U_t=\sqrt{x_0}+\int_0^t \ee^{bs/2}\,\mathrm dW_s,\qquad \widetilde{U}_t=\sqrt{x_0}+\int_0^t \ee^{b\underline{s}/2}\,\mathrm dW_s.
\]
It\^o's formula and strong uniqueness therefore give
$X_t=\ee^{-bt}((\Gamma U)(t))^2$ (see \cite{HH17, HHR25} for details). 
We decompose the error and obtain
\begin{equation}\label{eq:X_R_nu1/2_decompostion}
	|X_1-\ee^{-b}\widehat U_N^{2}|\le e^{-b}|((\Gamma U)(1))^2-((\Gamma \widetilde{U})(1))^2|+e^{-b}|((\Gamma \widetilde{U})(1))^2-\widehat U_N^2|
\end{equation}
Since $\ee^{bt/2}$ is Lipschitz on $[0, 1]$, Doob's maximal inequality and It\^o isometry yield
\[
	\|\sup_{t\le1}|U_t-\widetilde{U}_t|\|_2\le Ch,  \qquad \|\sup_{t\le1}|U_t|\|_2\le C, \qquad \|\sup_{t\le1}|\widetilde{U}_t|\|_2 \le C.
\]
For $m_u(s)=\min(0,\inf_{a\le s}u(a))$ we have
$|m_u(s)-m_v(s)|\le\sup_{a\le s}|u(a)-v(a)|$. Thus
\begin{equation}\label{eq:Gamma_nu1/2_bound}
 \sup_{s\le t}|(\Gamma u)(s)-(\Gamma v)(s)|\le 2\sup_{s\le t}|u(s)-v(s)|,\qquad
 \E\sup_{s\le t}|(\Gamma u)(s)|^2\le 4\E\sup_{s\le t}|u(s)|^2.
\end{equation}
Applying the Cauchy--Schwarz inequality again, we immediately obtain
\[
 	\E|((\Gamma U)(1))^2-((\Gamma \widetilde{U})(1))^2|\le Ch.
\]

We now turn to estimating the error of the second term on the right side of \eqref{eq:X_R_nu1/2_decompostion}. 
Since the recursion uses the smallest mesh value, using $\max\{u-v, 0\}=u-\min\{u, v\}$ and mathematical induction, we obtain
\begin{equation}\label{eq:R_k_nu1/2}
		\widehat U_{k+1}=\widetilde{U}_{t_{k+1}}-\min(0, \min_{0\le j\le k+1}\widetilde{U}_{t_j})\le (\Gamma \widetilde{U})(t_{k+1}).
\end{equation}
The process $(\Gamma \widetilde{U})(t)-\widetilde{U}_t$ increases only when $(\Gamma \widetilde{U})(t)=0$. 
Applying It\^o's formula together with this property, we obtain
\[
	((\Gamma \widetilde{U})(t))^2=x_0+\int_0^t\ee^{b\underline{s}}\,\mathrm ds+2\int_0^t\ee^{b\underline{s}/2}(\Gamma \widetilde{U})(s)\,\mathrm dW_s.
\]
Taking expectations, using the It\^o isometry and \eqref{eq:Gamma_nu1/2_bound}, we obtain
\begin{equation}\label{eq:Gamma_nu1/2}
	\E[((\Gamma \widetilde{U})(1))^2]=x_0+\E[\int_0^1\ee^{b\underline{s}}\,\mathrm ds]=x_0+\E[\sum_{k<N}\ee^{bt_k}H_k].
\end{equation}
Write $u_{-}=\max(-u,0)$. For $k<N$, $H_k$ is $\mathcal F_{t_k}$-measurable, so $G_k=(W_{t_{k+1}}-W_{t_k})/\sqrt{H_k}$ is conditionally standard normal.
Squaring the projection update in \eqref{eq:projection},
using \((u_+)^2=u^2-(u_-)^2\) and taking conditional
expectations, we obtain
\begin{align*}
	\E_k\bigl[\widehat U_{k+1}^2\bigr]&=\E_k\Bigl[\bigl(\widehat U_k+\ee^{bt_k/2}\sqrt{H_k}G_k\bigr)^2
        -\bigl[\bigl(\widehat U_k+\ee^{bt_k/2}\sqrt{H_k}G_k\bigr)_{-}\bigr]^{2}\Bigr]
	\\
	&=\widehat U_k^2+\ee^{bt_k}H_k-\E_k\Bigl[\bigl[\bigl(\widehat U_k+\ee^{bt_k/2}\sqrt{H_k}G_k\bigr)_{-}\bigr]^{2}\Bigr]
\end{align*}
Taking expectations and applying the tower property, we obtain
\[
	\E\bigl[\widehat U_N^2\bigr]=x_0+\E\biggl[\sum_{k<N}\ee^{bt_k}H_k\biggr] -\E\biggl[\sum_{k<N}\bigl[\bigl(\widehat U_k+\ee^{bt_k/2}\sqrt{H_k}G_k\bigr)_{-}\bigr]^{2}\biggr]\le x_0+\ee^{b}.
\]
Since $0\le \widehat U_N\le(\Gamma \widetilde{U})(1)$, combining \eqref{eq:Gamma_nu1/2} and using Tonelli's Lemma yields
\begin{equation}\label{eq:overshoots}
	\begin{aligned}
		\E\Bigl[\bigl|((\Gamma \widetilde{U})(1))^2-\widehat U_N^2\bigr|\Bigr]
		&\,=\E\biggl[\sum_{k<N}\bigl[\bigl(\widehat U_k+\ee^{bt_k/2}\sqrt{H_k}G_k\bigr)_{-}\bigr]^{2}\ind_{\{\widehat U_k\le h\}}\biggr]
		\\
		&\,\quad +\sum_{j=0}^{\infty}\E\biggl[\sum_{k<N}\bigl[\bigl(\widehat U_k+\ee^{bt_k/2}\sqrt{H_k}G_k\bigr)_{-}\bigr]^{2}\ind_{\{h2^j<\widehat U_k\le h2^{j+1}\}}\biggr]
		\\
		&\,=:I_{-1}+\sum_{j=0}^{\infty}I_j.
	\end{aligned}
\end{equation}

To bound $I_j$, $j=-1, 0, \ldots$, fix a constant $r\ge h$ and define 
the convex function
\[
	J_r(u)=((u_+)^2-((u-2r)_+)^2)/2. 
\]
It is quadratic on $[0,2r]$ and linear above $2r$. 

For $\widehat U_k \le r$, we have $H_k \le K^{-1}(\widehat U_k+h)^2\bigl(1+\log(1+\widehat U_k/h)\bigr)^{-1} \le 4r^2/K$. 
Set $z_k=\ee^{bt_k/2}\sqrt{H_k}G_k$. By convexity,
$D_k=J_r(\widehat U_k+z_k)-J_r(\widehat U_k)-J_r'(\widehat U_k)z_k\ge0$.
On $\{\widehat U_k\le r,\,0<G_k<1\}$ we have $0<z_k\le2\ee^{b/2}r/\sqrt K<r$,
so $D_k=z_k^2/2$. Since $J_r(u_+)=J_r(u)$ and $\E_k z_k=0$,
\begin{equation}\label{eq:J_nu1/2}
 \begin{aligned}
  \E_k J_r(\widehat U_{k+1})-J_r(\widehat U_k)
  &=\E_k D_k\\
  &\ge\tfrac12\ee^{bt_k}H_k\ind_{\{\widehat U_k\le r\}}\E_k[G_k^2\ind_{\{0<G_k<1\}}]
  \ge cH_k\ind_{\{\widehat U_k\le r\}}.
 \end{aligned}
\end{equation}
Using $J_r(u)\le 2ru$ for $u\ge0$ and the tower property, we obtain
\begin{equation}\label{eq:sumHk_nu1/2_bound}
	c\,\E\sum_{k<N} H_k\ind_{\{\widehat U_k\le r\}}
	\le \E J_r(\widehat U_N)-J_r(\widehat U_0)\le 2r(\E \widehat U_N^2)^{1/2}.
\end{equation}
For $I_{-1}$, using $(u+v)_{-}\le u_{-}\le |u|$ for $v\ge0$ and \eqref{eq:sumHk_nu1/2_bound} with $r=h$, we obtain 
\[
	I_{-1}
	\le \ee^{b}\E\biggl[\sum_{k<N}\ind_{\{\widehat U_k\le h\}}H_k\E_k\bigl[G_k^2\bigr]\biggr]\le Ch.
\]
We next treat the terms $I_j$ for $j = 0, 1, \dots$. 
Using H\"older's inequality, we obtain
\begin{align*}
	\E_k\Bigl[\bigl[\bigl(\widehat U_k+\ee^{bt_k/2}\sqrt{H_k}G_k\bigr)_{-}\bigr]^{2}\Bigr]
	&=\E_k\Bigl[\bigl(\widehat U_k+\ee^{bt_k/2}\sqrt{H_k}G_k\bigr)^2\ind_{\left\{G_k<-\widehat U_k\sqrt{H_k}^{-1}\ee^{-bt_k/2}\right\}}\Bigr]
	\\
	&\le \sqrt{3}\ee^{bt_k}H_k\Bigl(\mathbb{P}_k\bigl(G_k<-\widehat U_kH_k^{-1/2}\ee^{-bt_k/2}\bigr)\Bigr)^{1/2}.
\end{align*}
On the event \(\{2^jh<\widehat U_k\le 2^{j+1}h\}\), we have
\(\widehat U_k\ge h\). Since \(K\ge32\ee^b\), the definition
of \(H_k\) yields
\[
    \widehat U_k^2(4H_k)^{-1}\ee^{-b}\ge 2\bigl(1+\log(1+\widehat U_k/h)\bigr).
\] 
Using the tail estimate $\Pp_k(G_k<-a)\le\ee^{-a^2/2}$ for $a\ge0$ and \eqref{eq:sumHk_nu1/2_bound} with $r=2^{j+1}h$, we have
\begin{align*}
	I_j
	&\le C\E\biggl[\sum_{k<N}\ind_{\{2^jh<\widehat U_k\le 2^{j+1}h\}}H_k\exp\!\bigl(-\widehat U_k^2(4H_k)^{-1}\ee^{-bt_k}\bigr)\biggr]
	\\
	&\le C\E\biggl[\sum_{k<N}\ind_{\{2^jh<\widehat U_k\le 2^{j+1}h\}}H_k(1+\widehat U_k/h)^{-2}\biggr]
	\\
	&\le C2^{-2j}\E\biggl[\sum_{k<N}\ind_{\{\widehat U_k\le 2^{j+1}h\}}H_k\biggr] \le C2^{-j}h.
\end{align*}
Summing $I_{-1}$ together with $I_j$ for $j = 0, 1, \dots$ and substituting the result back into \eqref{eq:overshoots}, we obtain
\[
	\E\big[\big|((\Gamma \widetilde{U})(1))^2-\widehat U_N^2\big|\big]\le C(1+\sum_{j=0}^{\infty}2^{-j})h\le Ch. 
\]
Since $N\le 1+\sum_{k<N}H_k\bigl[h^{-1}+K(\widehat U_k+h)^{-2}\bigl(1+\log(1+\widehat U_k/h)\bigr)\bigr]$, we have
\[
		\E[N]
	\le 1+Ch^{-1}+Kh^{-2}\sum_{j=0}^{\infty}2^{-2j}(1+\log(2^{j+2}))
	\E\biggl[\sum_{k<N}H_k\ind_{\{\widehat U_k\le 2^{j+1}h\}}\biggr]\le Ch^{-1}.
\]
\end{proof}

For \(0<\nu<1/2\), Propositions~\ref{prop:lower}
and~\ref{prop:square} yield \(\fwde\asymp n^{-\nu/(1-\nu)}\).
For \(\nu\ge1/2\), the upper bound \(\fwde\le C/n\) from
Propositions~\ref{prop:square} and~\ref{prop:reflect} matches
\eqref{eq:random-lower}, so \(\fwde\asymp n^{-1}\).
This completes the forward part of Theorem~\ref{thm:main}.

\section{Upper error bounds for retrospective adaptive algorithms}
\label{sec:retrospective}
For \(0<d=2\nu<1\), no forward algorithm attains order one.
We prove \(\ade\le C/n\) by constructing a retrospective algorithm
that uses later observations to decide which earlier intervals to refine.

Let \(N\) count the distinct times in \((0,1]\) at which we observe
\(W\), including those used in the refinement tests. Let \(\mathcal D_{\rm obs}\)
be the \(\sigma\)-field generated by \(N\) and the observed time--value
pairs in the order of acquisition. Thus
\(\mathcal D_N=\mathcal D_{\rm obs}\vee\sigma(\xi)\).
We use \(\xi\) to generate a conditional copy \(W'\) satisfying
\[
 \mathcal L(W'\mid\mathcal D_{\rm obs})=\mathcal L(W\mid\mathcal D_{\rm obs}),
 \qquad W'\perp\!\!\!\perp W\mid\mathcal D_{\rm obs}.
\]

\begin{proposition}\label{retro:pair}
Assume that \(0<d<1\) and \(b,x_0>0\). Let \(X_1(W)\) be the
terminal value of the solution to \eqref{eq:sde} driven by \(W\), and let \(\widehat X_1^{(h)}\) be the terminal
approximation obtained by applying the scheme \eqref{retro:square}
to the conditional copy \(W'\). Then, for all sufficiently small
\(h>0\), we have
\begin{equation}\label{retro:bounds}
 \E N\le C/h,\qquad \E|X_1(W)-\widehat X_1^{(h)}|\le Ch.
\end{equation}
\end{proposition}

Taking \(h=C_*/n\) with \(C_*\) at least the constant in the
first bound of \eqref{retro:bounds} gives \(\E N\le n\) and
\(\ade\le C/n\) for all sufficiently large \(n\). Together with
\eqref{eq:random-lower}, this proves the retrospective part of
Theorem~\ref{thm:main}.

To prove Proposition~\ref{retro:pair}, we use the exact terminal
value \(X_1(W')\) to separate the discretization and coupling errors.
By the triangle inequality,
\[
 \E|X_1(W)-\widehat X_1^{(h)}|
 \le \E|X_1(W')-\widehat X_1^{(h)}|
    +\E|X_1(W)-X_1(W')|=:\mathrm{I}+\mathrm{II}.
\]
We construct the observation grid in Section~\ref{retro:grid}.
In Section~\ref{retro:output} we construct the numerical
approximation \(\widehat X_1^{(h)}\) and bound \(\mathrm{I}\). We use the estimates for the refinement rule in
Section~\ref{retro:auxiliary} to bound \(\E N\) in
Section~\ref{retro:cost} and \(\mathrm{II}\) in
Section~\ref{retro:coupling}.

\subsection{Construction of the observation grid}\label{retro:grid}
Write \(R_v=\sqrt{X_v}\). When \(R_s\) is small, replacing the
Brownian bridge on \(I=[s,t]\) can cause a large relative change
in \(X_t\). If the two solutions share the Brownian increments
after \(t\) and meet at zero in \([t,1]\), their terminal values
agree by pathwise uniqueness. We use increments before \(s\) to
choose the grid on \(I\). Observations on \(I\) and after \(t\)
allow us to test for such a meeting.

Each node represents an interval. Starting from the root \([0,1]\),
we split selected intervals into four equal subintervals. At depth
\(j\), write \(r=2^{-j}\) and \(J=j+1\), so that \(|I|=r^2\).
The intervals we retain without splitting are the leaves.

\begin{construction}\label{retro:tree}
Fix \(0<h<1/2\). Given \(W_0=0\), we first observe \(W_1\) and
visit the root. We visit children from left to right and reuse
all known values. At depth \(j\), set
\[
 L=\log(\ee/h),\qquad K=\big\lceil(100+100/d)J^2L\big\rceil .
\]

At \(I=[s,t]\), observe \(W_s\) and \(W_t\). To choose the number
\(m\) of subintervals in the grid on \(I\), put
\[
 \mathcal U=\{2^a r^{3/2}:a=0,1,\ldots,\ 2^{a+1}r^{3/2}\le r\},
 \qquad \vartheta=|\mathcal U|=\lfloor j/2\rfloor .
\]
If \(s\ge r\) and \(\vartheta>0\), observe \(W_{s-2u}\) and \(W_{s-u}\)
for \(u\in\mathcal U\) and set
\begin{equation}\label{retro:past}
 G_I=\left\{\sum_{u\in\mathcal U}
       \frac{W_{s-2u}-W_{s-u}}{\sqrt u}\ge \vartheta^{3/4}\right\}.
\end{equation}
Otherwise set \(G_I=\varnothing\). A large sum of reversed
increments suggests that \(R_s\) is small. We therefore prescribe
a finer grid on \(G_I\) by setting
\begin{equation}\label{retro:mesh}
 m_*=h^{-1}r^d\big(J^2\ind_{G_I}+J^{-6}\ind_{G_I^c}\big),
 \qquad m=\lceil m_*\rceil .
\end{equation}
On every interval \(I\) retained as a leaf, we observe
\(W_{s+ir^2/m}\) for \(i=0,\ldots,m\). If \(m_*\le1\), retain
\(I\) without testing it.

If \(m_*>1\), we test for a hit at zero in \([t,1]\).
Divide \(I\) into \(K\) equal subintervals, observe \(W\) at the
resulting grid points, and set
\begin{equation}\label{retro:amplitude}
 M=\max_{0\le i\le K}\frac{|W_{s+ir^2/K}-W_s|}{r},
 \qquad A=8\ee^{b/2}(2+M),\qquad D_0=(A+1)r .
\end{equation}
Write \(\ell=1-t\) and \(w_v=W_{t+v}-W_t\) for \(0\le v\le\ell\).
Intersect \([0,\ell]\) with
\[
 [0,r^2],\quad [r^2,2r^2],\quad [2r^2,4r^2],\quad\ldots
\]
and divide each intersection of positive length into \(K\) equal
subintervals. Observe \(w\) at all grid points before scanning the subintervals
in increasing order. For consecutive points \(v_i,v_{i+1}\),
starting at \(v_0=0\), put
\[
 \ell_i=v_{i+1}-v_i,\qquad U_i=w_{v_i}+J^{-1}\sqrt{v_i+r^2}.
\]

On every interval of positivity, the radius \(R=\sqrt X\)
satisfies
\begin{equation}\label{retro:rad}
 \mathrm dR_v=\mathrm dW_v-\left(\frac{c_0}{R_v}+\frac b2 R_v\right)\mathrm dv,
 \qquad c_0=(1-d)/2>0.
\end{equation}
This follows by applying It\^o's formula away from zero, first
from rational starting times and then by continuity within each
excursion.

To derive the test, suppose \(R_t\le D_0\) and put
\(D(v)=R_{t+v}-w_v\). We seek upper bounds \(D_i\) for \(D(v_i)\)
up to the first zero of \(R\) at or after \(t\). On \(\mathcal R_I\)
in \eqref{retro:osc}, \(w_v\le U_i\) for \(v\in[v_i,v_{i+1}]\).
Before this zero, \(0<R_{t+v}\le D(v)+U_i\), so \eqref{retro:rad} gives
\[
 D'(v)=-\frac{c_0}{R_{t+v}}-\frac b2R_{t+v}
       \le-\frac{c_0}{D(v)+U_i}.
\]
Hence \(\frac{\mathrm d}{\mathrm dv}(D(v)+U_i)^2\le-(1-d)\).
If \(D(v_i)\le D_i\) and \(R\) stays positive on \([t,t+v_{i+1}]\),
integration yields
\[
 0<(D(v_{i+1})+U_i)^2\le(D_i+U_i)^2-(1-d)\ell_i.
\]
Since \(D_i+U_i\ge R_{t+v_i}>0\), this requires
\(D_i+U_i>\sqrt{(1-d)\ell_i}\).

Accordingly, retain \(I\) at the first subinterval satisfying
\begin{equation}\label{retro:test}
 D_i+U_i\le\sqrt{(1-d)\ell_i}.
\end{equation}
If the current subinterval fails this test, set
\begin{equation}\label{retro:step}
 D_{i+1}=\sqrt{(D_i+U_i)^2-(1-d)\ell_i}-U_i .
\end{equation}
On \(\mathcal R_I\cap\{R_t\le D_0\}\), induction from \(D(0)=R_t\)
gives \(D(v_i)\le D_i\) before the first zero. A successful test
then implies a hit by time \(1\). The test uses only observations
of \(W\), and failure does not exclude a hit.

If \(m_*>1\) and no subinterval satisfies \eqref{retro:test}, split \(I\)
and visit its four children. In particular, we split \(I\) whenever
\(m_*>1\) and \(t=1\), since there are no future subintervals.
\end{construction}

Each new observation time is a measurable function of the preceding
observations. In \eqref{retro:past}, \(2u\le r\le s\), so the
corresponding times lie in \([0,s]\). By \eqref{retro:mesh}, a
split at depth \(j\) requires
\[
 1<m_*\le h^{-1}2^{-jd}J^2\le C_d h^{-1}2^{-jd/2}.
\]
Including the children of the last possible split gives a
deterministic depth bound \(j_h\) with
\begin{equation}\label{retro:depth}
 j_h\le C_d+(2/d)\log_2(1/h),\qquad
 \sum_{j=0}^{j_h}4^j\le C_d h^{-4/d}.
\end{equation}
For fixed \(h\), all grid sizes are bounded, so \(N\) also has
a deterministic upper bound.

\subsection{Numerical approximation via conditional Brownian bridges}
\label{retro:output}
We use the following lemma to simulate \(W'\) and, in
Section~\ref{retro:coupling}, to replace selected bridges.

\begin{lemma}\label{retro:kernel}
Let \(0=u_0<u_1<\dots<u_N=1\) be the observation times of
Construction~\ref{retro:tree} in increasing order, with zero
adjoined. Conditional on \(\mathcal D_{\rm obs}\), the restrictions of \(W\)
to \([u_{i-1},u_i]\), \(1\le i\le N\), are independent Brownian
bridges with the observed endpoints. Replacing any
\(\mathcal D_{\rm obs}\)-measurable selection of these bridges by their
counterparts in \(W'\) preserves both this conditional law and
the full observation record.
\end{lemma}
\begin{proof}
After observing \(W_1\), the algorithm uses only the data collected
so far to decide whether and where to sample next. The first
assertion follows from \cite[Lemma~1]{Y17} with \(\delta=T=1\)
in the notation of that paper.

Given \(\mathcal D_{\rm obs}\), the selection is fixed and \(W'\) is an
independent copy of \(W\). Independence across intervals then
gives the same conditional joint law after replacement.
Since all observed values are unchanged, the algorithm makes
the same queries in the same order and stops at the same step.
\end{proof}

To simulate \(W'\), set \(W'_{u_i}=W_{u_i}\) for \(0\le i\le N\)
and reuse all known values. For each new time \(z\), let \(a\) and \(c\)
be the nearest known times to its left and right, respectively. Set
\begin{equation}\label{retro:insert}
 W'_z=\frac{(c-z)W'_a+(z-a)W'_c}{c-a}
       +\sqrt{\frac{(z-a)(c-z)}{c-a}}\,\xi_z,
\end{equation}
where \(\xi_z\) is a standard normal draw from the seed, independent
of \(W\) and all previous draws. Given \(\mathcal D_{\rm obs}\) and the
previously simulated pairs, \(z\) is fixed. Thus \eqref{retro:insert}
samples the bridge on \([a,c]\) at \(z\). Conditioning also on
\(W'_z\) leaves two independent bridges, so we can repeat the
procedure.

To bound \(\mathrm{I}\), we apply \eqref{eq:square} to \(W'\)
with \(\delta=h^{1/d}\) in place of \(h\). On the internal grid, we set
\((\widetilde t_0,\widetilde Y_0)=(0,x_0)\)
and, while \(\widetilde t_k<1\), use the recursion
\begin{equation}\label{retro:square}
 \begin{split}
  \widetilde\Delta_k
    &= (1-\widetilde t_k)\wedge\delta\wedge\delta\sqrt{\widetilde Y_k+\delta^2},
    \qquad \widetilde t_{k+1}=\widetilde t_k+\widetilde\Delta_k,\\
  \widetilde Y_{k+1}
    &= \mathcal S_{\widetilde\Delta_k}
       \bigl(\widetilde Y_k,
       W'_{\widetilde t_{k+1}}-W'_{\widetilde t_k}\bigr).
 \end{split}
\end{equation}%
If \(W'_{\widetilde t_{k+1}}\) is unknown, we use \eqref{retro:insert}.
At \(N_{\rm sq}=\min\{k:\widetilde t_k=1\}\), we return
\(\widehat X_1^{(h)}=\widetilde Y_{N_{\rm sq}}\).

Let \(N_{\rm insert}\) count the values of \(W'\) generated by \eqref{retro:insert}.
Each step requires at most one insertion and each nonfinal step
has length at least \(\delta^2\). Thus
\(N_{\rm insert}\le N_{\rm sq}\le\lceil\delta^{-2}\rceil\).
Since \(W'\) has Wiener law, Proposition~\ref{prop:square} with
\(K_\delta=\delta^{d-1}\) gives, for sufficiently small \(h\),
\begin{equation}\label{retro:internal}
 \begin{aligned}
 &\E N_{\rm insert}\le\E N_{\rm sq}\le C\delta^{d-2}
                          =C h^{-(2-d)/d},\\
 &\E|X_1(W')-\widehat X_1^{(h)}|\le C\delta^d=Ch.
 \end{aligned}
\end{equation}
Thus \(\mathrm{I}\le Ch\), and no further observations of \(W\)
are needed. It remains to bound \(\E N\) and \(\mathrm{II}\).

\subsection{Auxiliary estimates for the refinement rule}\label{retro:auxiliary}
In this subsection, we establish two lemmas for the subsequent
analysis. The first estimates how often past increments fail to
detect a small initial state. The second gives conditions under
which a successful test implies coalescence at zero and bounds
the probability that the test fails.

\subsubsection{Detecting small initial states from past increments}
For \(0\le j\le j_h\), the set of all candidate intervals
at depth \(j\) is
\[
 \mathcal I_j=\big\{[kr^2,(k+1)r^2]:k=0,\ldots,4^j-1\big\},
 \qquad r=2^{-j}.
\]
For the analysis, we define the tests at every node
\(I=[s,t]\in\mathcal I_j\), including those the algorithm never visits.
Then \(G_I\in\mathcal F_s\) and \(m_*,m\) are
\(\mathcal F_s\)-measurable. The local error bound
\eqref{retro:local-error} involves the weight
\begin{equation}\label{retro:weight}
 B(y,r)=r^3\big((y\vee r)^{-1}+1+y^2\big).
\end{equation}
The first term is largest near zero. The sharper estimate on
\(G_I^c\) below justifies using the finer grid only on \(G_I\).

\begin{lemma}\label{retro:filter}
Uniformly over these nodes,
\begin{align}
 &\Pp(G_I)\le C\ee^{-c\sqrt J},\qquad
 \E B(R_s,r)\le C r^{2+d},\label{eq:G_I_B_bound}\\
 &\E[\ind_{G_I^c}B(R_s,r)]\le C r^{2+d}J^{-10}.\label{eq:1_B_bound}
\end{align}
\end{lemma}
\begin{proof}
For \(s\ge r\) and \(\vartheta>0\), the intervals in \eqref{retro:past}
have disjoint interiors. The sum has law \(\mathcal N(0,\vartheta)\), so
\(\Pp(G_I)\le\ee^{-\sqrt{\vartheta}/2}\). Otherwise \(G_I=\varnothing\).
By \eqref{eq:smallstate}, \(\Pp(R_s\le a)\le Ca^d\) for all \(a>0\),
the bound being trivial for \(a>1\). Since \(d<1\),
\begin{equation}\label{retro:bands}
 \E[(R_s\vee a)^{-1}]
 \le a^{-1}\Pp(R_s\le a)+\sum_{i\ge0}
       \frac{\Pp(R_s\le2^{i+1}a)}{2^ia}
 \le C a^{d-1}.
\end{equation}
Taking \(a=r\) and using \(\E R_s^2=q_s x_0+d\gamma_s\) gives
\eqref{eq:G_I_B_bound}.

To prove \eqref{eq:1_B_bound}, put \(\beta=12/(1-d)\) and
\(z=rJ^\beta\). Take \(j\) large enough that \(z^2\le r^{3/2}\).
We claim that
\begin{equation}\label{retro:miss}
 \Pp(R_s\le z,G_I^c)\le Cz^d\ee^{-cJ}.
\end{equation}
If \(s<r\), then \(z^2+2\gamma_s\le3r\), so \eqref{eq:smallstate}
gives
\[
 \Pp(R_s\le z)\le
 \ee z^d(z^2+2\gamma_s)^{-d/2}
 \exp\!\left(-\frac{q_s x_0}{z^2+2\gamma_s}\right)
 \le Cz^d\ee^{-c/r}.
\]

Suppose \(s\ge r\). Put \(\tau_v=s-v\) and
\(\lambda_v=2q_{\tau_v}/(z^2+2\gamma_{\tau_v})\).
By the CIR Laplace transform,
\begin{equation}\label{retro:transform}
 \mathcal M_v=\E[\ee^{-X_s/z^2}\mid\mathcal F_v]
 =\left(\frac{z^2}{z^2+2\gamma_{\tau_v}}\right)^{d/2}
    \ee^{-\lambda_v X_v/2},\qquad 0\le v\le s.
\end{equation}
As in \eqref{eq:smallstate}, \(\mathcal M_0\le Cz^d\). It\^o's formula gives
\(\mathrm d\mathcal M_v=-\lambda_v R_v \mathcal M_v\,\mathrm dW_v\).

The intervals \([s-2u,s-u)\), \(u\in\mathcal U\), partition
\([a_0,a_1)=[s-2^{\vartheta}r^{3/2},s-r^{3/2})\). Define a continuous
martingale \(M_v\) by \(M_{a_0}=0\) and \(\mathrm dM_v=u^{-1/2}\mathrm dW_v\)
on each such interval. The sum in \eqref{retro:past} is
\(-M_{a_1}\), so \(G_I^c=\{M_{a_1}>-\vartheta^{3/4}\}\).

For \(\theta>0\), the drift of \(\mathcal M_v\ee^{\theta M_v}\) is positive
near \(X_v=0\). To make it negative throughout, we add a bounded
term to the exponent. Set
\[
 \varepsilon=\frac{\ee^{-b}}{6(1+b)},\qquad
 \theta=\frac{\varepsilon d}{2\ee},\qquad
 L_v=\mathcal M_v\exp\!\big(\theta(M_v+\varepsilon\ee^{-X_v/\tau_v})\big).
\]
On \([s-2u,s-u)\), put \(y=X_v/\tau_v\) and
\(p=\sqrt{\tau_v/u}-2\varepsilon\sqrt y\,\ee^{-y}\).
It\^o's formula yields
\begin{equation}\label{retro:tilt}
 \begin{aligned}
 \frac{\mathrm dL_v}{L_v}
 =\frac{\theta p-\tau_v\lambda_v\sqrt y}{\sqrt{\tau_v}}\,\mathrm dW_v+\frac{\theta}{\tau_v}
 \Big[\varepsilon\ee^{-y}\big((1+b\tau_v)y-d\big)
 -\tau_v\lambda_v p\sqrt y+\tfrac12\theta p^2\Big]\,\mathrm dv .
 \end{aligned}
\end{equation}
Since \(z^2\le u\le\tau_v\le2u\) and \(\gamma_{\tau_v}\le\tau_v\),
we have \(\tau_v\lambda_v\ge2\ee^{-b}/3=4(1+b)\varepsilon\).
Also, \(\sqrt y\,\ee^{-y}\le1\) gives \(1/2\le p\le\sqrt2\) and
\(y\ee^{-y}\le\sqrt y\). The bracket in \eqref{retro:tilt} is
therefore at most
\[
 \theta-\varepsilon\big(d\ee^{-y}+\sqrt y\big)
 \le\theta-\varepsilon d/\ee=-\theta,
\]
where we use \(d\ee^{-y}\ge d/\ee\) for \(y\le1\) and
\(\sqrt y>1\) for \(y>1\).

Thus \(\tau_v^{-\theta^2}L_v\) is a nonnegative local
supermartingale and hence a supermartingale. Since
\(\tau_{a_0}/\tau_{a_1}=2^{\vartheta}\),
\(\E L_{a_1}\le2^{-\theta^2 \vartheta}\E L_{a_0}
\le2^{-\theta^2 \vartheta}\ee^{\theta\varepsilon}\mathcal M_0\).
Using \(G_I^c\in\mathcal F_{a_1}\) and
\(\ind_{\{R_s\le z\}}\le\ee\,\ee^{-X_s/z^2}\), we obtain
\[
 \begin{aligned}
 \Pp(R_s\le z,G_I^c)
 &\le \ee\,\E[\ind_{G_I^c}\mathcal M_{a_1}]
 \le \ee^{1+\theta \vartheta^{3/4}}\E L_{a_1}\\
 &\le Cz^d\exp\!\big(\theta \vartheta^{3/4}-\theta^2 \vartheta\log 2\big)
 \le Cz^d\ee^{-cJ},
 \end{aligned}
\]
since \(\vartheta=\lfloor j/2\rfloor\). This proves \eqref{retro:miss}.

Splitting at \(z\) and using \eqref{retro:miss} together with
\eqref{retro:bands} at \(a=z\), we obtain
\[
 \begin{aligned}
 \E[\ind_{G_I^c}(R_s\vee r)^{-1}]
 &\le r^{-1}\Pp(R_s\le z,G_I^c)+\E[(R_s\vee z)^{-1}]\\
 &\le C r^{d-1}\big(J^{d\beta}\ee^{-cJ}+J^{-12}\big).
 \end{aligned}
\]
Since \(r^3\E(1+R_s^2)\le Cr^3\le Cr^{2+d}J^{-10}\), this proves
\eqref{eq:1_B_bound} for large \(j\). Increasing \(C\) covers the
remaining depths.
\end{proof}

\subsubsection{Coalescence at zero under common future increments}
The test \eqref{retro:test} uses only grid values. To control
the oscillations of \(W\) between grid points, define
\begin{equation}\label{retro:osc}
 \begin{aligned}
 \mathcal L_I&=\bigcap_{a=0}^{K-1}
 \left\{\sup_{0\le v\le r^2/K}
 |W_{s+ar^2/K+v}-W_{s+ar^2/K}|\le r\right\},\\
 \mathcal R_I&=\bigcap_i
 \left\{\sup_{v_i\le v\le v_{i+1}}|w_v-w_{v_i}|
                  \le J^{-1}\sqrt{v_i+r^2}\right\}.
 \end{aligned}
\end{equation}
There are at most \(1+2j\) future windows, each with \(K\) subintervals
satisfying \(K\ell_i\le v_i\vee r^2\le v_i+r^2\). For
\(\mathcal H_I=\mathcal L_I\cap\mathcal R_I\), the reflection
principle and a union bound give
\begin{equation}\label{retro:bad}
 \Pp(\mathcal H_I^c)
 \le CJK\exp\!\left(-\frac{K}{2J^2}\right)
 \le C_d h^{40+40/d}=:\varepsilon_h.
\end{equation}
Indeed, \(J\le C_dL\) by \eqref{retro:depth}, and the exponential
is at most \((h/\ee)^{50+50/d}\). Since \(w\) is independent of
\(\mathcal F_t\),
\(\Pp(\mathcal R_I^c\mid\mathcal F_t)=\Pp(\mathcal R_I^c)\le\varepsilon_h\).

For every node \(I\), let \(F_I\) be the event that no future subinterval
satisfies \eqref{retro:test}, whether or not \(I\) is tested.
If \(t=1\), \(F_I\) holds automatically. The next lemma bounds
the failure probability used in Section~\ref{retro:cost}.

\begin{lemma}\label{retro:hit}
On \(\mathcal L_I\cap\{R_s\le Ar/2\}\), we have \(R_t<D_0=(A+1)r\).
On \(\mathcal R_I\cap F_I^c\), a solution driven by \(w\) after
\(t\) hits zero in \([t,1]\) if \(R_t\le D_0\). Moreover,
\begin{equation}\label{retro:failure}
 \Pp(F_I\mid\mathcal F_t)
 \le C(1+A)^{2-d}a_I+\varepsilon_h,
 \qquad a_I=\left(\frac{r}{r\vee\sqrt{1-t}}\right)^{2-d}.
\end{equation}
\end{lemma}
\begin{proof}
On \(\mathcal L_I\), \(\sup_{s\le v\le t}|W_v-W_s|\le(M+1)r\).
If \(R_s\le Ar/2\) and \(R>0\) on \(I\), the negative drift in
\eqref{retro:rad} gives \(R_t\le Ar/2+(M+1)r<D_0\).
If \(R_t>0\) and \(R\) vanishes on \(I\), let \(\tau\) be its last
zero there. For \(\tau<u<t\), we have \(R_t\le R_u+W_t-W_u\).
Letting \(u\downarrow\tau\) gives
\[
 R_t\le W_t-W_\tau
 \le 2\sup_{s\le v\le t}|W_v-W_s|
 \le 2(M+1)r<D_0.
\]

Put \(G(v)=2J^{-1}\sqrt{v+r^2}\). On \(\mathcal R_I\),
\begin{equation}\label{retro:envelope}
 w_v\le U_i<w_v+G(v),\qquad v_i\le v\le v_{i+1}.
\end{equation}
Indeed, \eqref{retro:osc} gives \(U_i\le w_v+G(v_i)\), with
strict inequality at \(v_i\), and \(G\) is strictly increasing.
The first inequality in \eqref{retro:envelope} and the argument
in Construction~\ref{retro:tree} give the second assertion.

To prove \eqref{retro:failure}, assume \(\ell>r^2\), since otherwise
\(a_I=1\). For fixed \(I\), \(w\) is Brownian with respect to
\((\mathcal F_{t+v})\). Define
\[
 \begin{aligned}
 \tau_f
 &=\ell\wedge\inf\{v_i:D_i+U_i\le\sqrt{(1-d)\ell_i}\}\\
 &\quad\wedge\min_i\inf\{v\in[v_i,v_{i+1}]:w_v+G(v)\le U_i\},
 \end{aligned}
\]
where \(\inf\varnothing=\infty\) and the first infimum is over
subintervals reached by the recursion. Since \(D_0\) is
\(\mathcal F_t\)-measurable, \(D_i,U_i\) are
\(\mathcal F_{t+v_i}\)-measurable on each such subinterval.
Thus \(\tau_f\) is a stopping time by continuity of \(w+G\).
By \eqref{retro:envelope}, \(\tau_f=\ell\) on \(F_I\cap\mathcal R_I\).

Set \(\widehat D_0=D_0\) and, for \(v_i<\tau_f\), interpolate by
\[
 \widehat D_v=\sqrt{(D_i+U_i)^2-(1-d)(v-v_i)}-U_i,
 \qquad v_i\le v\le v_{i+1}\wedge\tau_f.
\]
The formula is fixed at \(v_i\) and the pieces agree by
\eqref{retro:step}, so \(\widehat D\) is continuous and adapted
up to \(\tau_f\). Since \eqref{retro:test} fails on these subintervals,
\(\widetilde R_v:=\widehat D_v+w_v+G(v)\ge\widehat D_v+U_i>0\). Hence
\[
 \mathrm d\widetilde R_v=\mathrm dw_v+\left(G'(v)-\frac{c_0}{\widehat D_v+U_i}\right)\,\mathrm dv,\qquad
 G'(v)-\frac{c_0}{\widehat D_v+U_i}
 \le G'(v)-\frac{c_0}{\widetilde R_v}.
\]

By the proof of Lemma~\ref{lem:bridge}, a squared Bessel process
of dimension \(d\) started at \(x^2\), \(x>0\), avoids zero up to
time \(a>0\) with probability
\begin{equation}\label{retro:survive}
 u(a,x)=\frac{1}{\Gamma(1-d/2)}
 \int_0^{x^2/(2a)}y^{-d/2}\ee^{-y}\,\mathrm dy
 \le C_d(x/\sqrt a)^{2-d}.
\end{equation}
We have \(u(0+,x)=1\), \(u_x>0\) and \(u_a=u_{xx}/2-c_0u_x/x\).
To control the drift due to \(G'\), put \(q=J/(J+1)\) and set
\[
 S_v=\left(1+\frac{v\wedge\tau_f}{r^2}\right)^{-1/(2J)}
 u\bigl(\ell-(v\wedge\tau_f),\widetilde R_{v\wedge\tau_f}\bigr)^q,
 \qquad 0\le v<\ell.
\]
For \(v<\tau_f\), write \(p=(u_x/u)(\ell-v,\widetilde R_v)\). By It\^o's
formula, the drift of \(S_v\) divided by \(S_v\) is at most
\[
 qG'(v)p-\frac{q(1-q)}2p^2-\frac1{2J(v+r^2)}
 =-\frac{q(1-q)}2\left(p-\frac{G'(v)}{1-q}\right)^2.
\]
Since \(0\le S_v\le1\), \(S\) is a supermartingale by localization.
On \(F_I\cap\mathcal R_I\), \(\widetilde R_\ell>0\), so
\(u(\ell-v,\widetilde R_v)\to1\) as \(v\uparrow\ell\).
Conditional Fatou's lemma and \eqref{retro:survive} give
\[
 \Pp(F_I\cap\mathcal R_I\mid\mathcal F_t)
 \le (1+\ell/r^2)^{1/(2J)}u(\ell,\widetilde R_0)^q
 \le C(1+A)^{2-d}a_I,
\]
since \(\widetilde R_0=(A+1+2/J)r\), \(1+\ell/r^2\le4^j\) and
\((\sqrt\ell/r)^{(2-d)(1-q)}\le 2^{j(2-d)/(J+1)}\le4\).
Adding \(\Pp(\mathcal R_I^c\mid\mathcal F_t)\) proves
\eqref{retro:failure}.
\end{proof}

\subsection{Expected number of observations}\label{retro:cost}
We prove \(\E N\le C/h\) for Construction~\ref{retro:tree}.
Let \(V_I\) be the event that the algorithm visits \(I\) and
computes \(m_*\), and \(T_I=V_I\cap\{m_*>1\}\) the event that it
tests \(I\).

Both endpoints of a leaf are known, so its grid adds at most
\(m-1=\lceil m_*\rceil-1\le m_*\) observations. At depth \(j\),
the local grid and at most \(1+2j\) future windows require at most
\((K-1)+(1+2j)K\le 2JK\) additional observations per test.
Each visit at this depth requires at most
\(2+2\lfloor j/2\rfloor\le J+1\) preliminary observations,
including the two endpoints and two values per scale in
\eqref{retro:past}. Since the initial observation \(W_1\)
suffices for the root, summing over all visits gives
\[
 N\le 1+
 \underbrace{\sum_{j=0}^{j_h}\sum_{I\in\mathcal I_j}
 m_*\ind_{V_I}}_{\text{leaf grids}}
 +\underbrace{\sum_{j=0}^{j_h}2JK
 \sum_{I\in\mathcal I_j}\ind_{T_I}}_{\text{tests}}
 +\underbrace{\sum_{j=0}^{j_h}(J+1)
 \sum_{I\in\mathcal I_{j}}\ind_{V_I}}_{\text{preliminary observations}}.
\]
The algorithm visits all four children of \(P\) exactly when
\(P\) splits. Thus \(V_I=T_P\cap F_P\) for each child \(I\) of
\(P\), and for \(0\le j<j_h\),
\[
 \sum_{I\in\mathcal I_{j+1}}\ind_{V_I}
 =4\sum_{P\in\mathcal I_j}\ind_{T_P\cap F_P}
 \le 4\sum_{P\in\mathcal I_j}\ind_{T_P}.
\]
Combining the last two sums in the bound for \(N\) gives
\[
 N\le 1+\sum_{j=0}^{j_h}\sum_{I\in\mathcal I_j}m_*\ind_{V_I}
 +\sum_{j=0}^{j_h}\big(2JK+4(J+2)\big)
 \sum_{I\in\mathcal I_j}\ind_{T_I}=:1+I_1+I_2,
\]
where \(2JK+4(J+2)\le C_dJ^3L\) by the definition of \(K\).

For \(I=[s,t]\) with parent \(P=[s_P,t_P]\), Brownian scaling
in \eqref{retro:amplitude} gives \(\sup_P\E(1+A_P)^{4-2d}<\infty\).
Since \(V_I\subseteq F_P\), \eqref{retro:failure} and
Cauchy--Schwarz yield, for \(E\in\mathcal F_{t_P}\),
\[
 \Pp(V_I\cap E)
 \le \E[\ind_E\Pp(F_P\mid\mathcal F_{t_P})]
 \le C a_P\Pp(E)^{1/2}+\varepsilon_h.
\]
Take \(E=\Omega\) and \(E=G_I\in\mathcal F_s\subseteq\mathcal F_{t_P}\).
For \(1\le j\le j_h\), \eqref{retro:failure}, \eqref{retro:depth}
and \eqref{retro:bad} give
\[
 \sum_{P\in\mathcal I_{j-1}}a_P
 =1+\sum_{k=1}^{4^{j-1}-1}k^{-1+d/2}\le C_d r^{-d},
 \qquad 4^j\varepsilon_h\le C_d\ee^{-c\sqrt J}.
\]
Summing over children and using \eqref{eq:G_I_B_bound} gives,
with \(C\) enlarged to include the root,
\begin{equation}\label{retro:visits}
 \sum_{I\in\mathcal I_j}\Pp(V_I)\le C r^{-d},\qquad
 \sum_{I\in\mathcal I_j}\Pp(V_I\cap G_I)
 \le C r^{-d}\ee^{-c\sqrt J}.
\end{equation}
Thus \eqref{retro:mesh} gives
\begin{equation}\label{retro:leaves}
 \E I_1=\sum_{j=0}^{j_h}\sum_{I\in\mathcal I_j}\E[m_*\ind_{V_I}]
 \le C h^{-1}\sum_{J\ge1}(J^2\ee^{-c\sqrt J}+J^{-6})\le C/h.
\end{equation}

For \(j\le j_*=(2d)^{-1}\log_2(1/h)\), \(T_I\subseteq V_I\) and
\(r^{-d}\le h^{-1/2}\). Thus \eqref{retro:visits} bounds the expected
testing cost on these levels by \(C_d L^5h^{-1/2}\le C_d/h\).
For \(j>j_*\), \(L\le C_dJ\) and \(\ind_{T_I}\le m_*\ind_{V_I}\).
Repeating the summation in \eqref{retro:leaves} with weight \(J^4\)
gives
\[
 \E I_2\le C_d L^5h^{-1/2}
  +C_d h^{-1}\sum_{J\ge1}(J^6\ee^{-c\sqrt J}+J^{-2})\le C_d/h.
\]
This proves the first bound in \eqref{retro:bounds}.

\subsection[Error bound for the conditional coupling]
  {Error bound for the conditional coupling}\label{retro:coupling}
To prove \(\mathrm{II}=\E|X_1(W)-X_1(W')|\le Ch\), we
first construct a common approximation on a single interval. We then
replace the bridges one leaf at a time and sum the resulting bounds.

\subsubsection[A common approximation on a single interval]
  {A common approximation on a single interval}
Replacing the bridges on a leaf \(I=[s,t]\) preserves the path
up to \(s\) and all observed values. We construct \(P_m\) from
\(R_s\), \(m\) and the \(m\) Brownian increments on the uniform
grid of \(I\). This gives a common approximation to \(X_t\).

On a tested leaf, the two paths share \(A\) and the increments
after \(t\). Suppose both satisfy the oscillation bounds in
\eqref{retro:osc}. Since the test succeeded, Lemma~\ref{retro:hit}
and comparison imply that the solutions meet at zero in \([t,1]\)
if \(R_s\le Ar/2\). Thus we need a local estimate only for
\(R_s>Ar/2\) on tested leaves and for all \(R_s\) on untested
leaves. To avoid conditioning on the future test, we associate
with each fixed candidate interval \(I\) the event
\begin{equation}\label{retro:keep}
 E_I=
 \big(\mathcal L_I\cap\{R_s>Ar/2\}\big)
 \cup
 \big(\mathcal L_I\cap\{m_*\le1,\ R_s\le Ar/2\}\big)
 \in\mathcal F_t .
\end{equation}
We define \(A\) and \(\mathcal L_I\) even if the algorithm never
observes the corresponding grid.

\begin{lemma}\label{retro:local}
There is a nonnegative integrable \(P_m\), measurable with respect
to \(R_s\), \(m\) and the \(m\) grid increments on \(I\), such that
\begin{equation}\label{retro:local-error}
 \E[\ind_{E_I}|X_t-P_m|\mid\mathcal F_s]\le C B(R_s,r)/m .
\end{equation}
\end{lemma}
\begin{proof}
Condition on \(\mathcal F_s\), so that \(R_s\) and \(m\) are fixed,
and write \(B_v^s=W_{s+v}-W_s\). We bound the contributions of
the two disjoint events in \eqref{retro:keep} separately.

First consider \(\mathcal L_I\cap\{R_s>Ar/2\}\). Here
\(\sup_{v\le r^2}|B_v^s|\le(M+1)r\). Up to the first time
\(Z_v=\ee^{bv/2}R_{s+v}\) reaches \(R_s/4\),
\eqref{retro:rad} and integration by parts give
\[
 \begin{aligned}
 Z_v
 &=R_s+\int_0^v\ee^{bu/2}\,\mathrm dB_u^s
       -c_0\int_0^v\frac{\ee^{bu}}{Z_u}\,\mathrm du\\
 &\ge R_s-2\ee^{b/2}(M+1)r-4c_0\ee^b r^2/R_s>R_s/4 .
 \end{aligned}
\]
The last inequality follows from \(R_s>4\ee^{b/2}(M+2)r\), since
\[
 \frac{2\ee^{b/2}(M+1)r}{R_s}+\frac{4c_0\ee^b r^2}{R_s^2}
 \le \frac{M+1}{2(M+2)}+\frac{c_0}{4(M+2)^2}<\frac34 .
\]
By continuity, \(Z_v\) never reaches \(R_s/4\) on \([0,r^2]\).
Hence \(R_{s+v}>\eta_b R_s\) throughout, where
\(\eta_b=\ee^{-b/2}/4\).

We therefore modify the drift below \(\eta_b R_s\).
Choose a smooth function \(\phi\) with bounded first and second
derivatives such that \(\phi(x)=1/x\) for \(x\ge\eta_b\) and
\(\phi(x)=0\) for \(x\le\eta_b/2\).
For \(R_s\ge r\), set
\[
 f_{R_s}(x)=-c_0 R_s^{-1}\phi(x/R_s)-bx/2,\qquad
 \mathrm dU_v=\mathrm dB_v^s+f_{R_s}(U_v)\,\mathrm dv,\qquad U_0=R_s .
\]
Thus \(U_v=R_{s+v}\) on the first event for \(0\le v\le r^2\).
For all \(x\in\R\),
\begin{equation}\label{retro:drift}
 \begin{aligned}
 |f_{R_s}(x)|&\le C(R_s^{-1}+|x|),&
 \|f_{R_s}''\|_\infty&\le C R_s^{-3},\\
 \|f_{R_s}'\|_\infty&\le L_{R_s}:=C(1+R_s^{-2}),&
 L_{R_s} r^2&\le C .
 \end{aligned}
\end{equation}

For \(R_s\ge r\), take \(\Delta=r^2/m\) and \(v_i=i\Delta\).
The Euler scheme for \(U\) gives
\[
 U_0^m=R_s,\qquad
 U_{i+1}^m=U_i^m+B^s_{v_{i+1}}-B^s_{v_i}+\Delta f_{R_s}(U_i^m),
 \qquad P_m=(U_m^m)^2 .
\]
For \(R_s<r\), set \(P_m=0\). Thus \(P_m\) uses neither \(M\)
nor the indicator of \(\mathcal L_I\).

For \(R_s\ge r\), \eqref{retro:drift}, Gronwall's inequality
and Doob's maximal inequality give
\[
 \Big(\E\big[\sup_{v\le r^2}|U_v|^2\mid\mathcal F_s\big]\Big)^{1/2}
 +\Big(\E\big[\max_{i\le m}|U_i^m|^2\mid\mathcal F_s\big]\Big)^{1/2}
 \le C(R_s+r+r^2/R_s)\le CR_s.
\]
Thus \(P_m\) is integrable since \(\E R_s^2<\infty\).
The error at \(v_k\) satisfies
\[
 U_{v_k}-U_k^m
 =D_k^m+\Delta\sum_{i<k}\big(f_{R_s}(U_{v_i})-f_{R_s}(U_i^m)\big),
\]
where \(D_k^m\) is the cumulative defect. With
\(\kappa(v)=\Delta\lfloor v/\Delta\rfloor\), It\^o's formula for
\(f_{R_s}(U_v)\) and integration by parts on each subinterval give
\[
 \begin{aligned}
 D_k^m
 &=\int_0^{v_k}\big(f_{R_s}(U_v)-f_{R_s}(U_{\kappa(v)})\big)\,\mathrm dv\\
 &=\int_0^{v_k}(\kappa(v)+\Delta-v) f_{R_s}'(U_v)\,\mathrm dB_v^s
   +\int_0^{v_k}(\kappa(v)+\Delta-v)
       \big(f_{R_s}'f_{R_s}+\tfrac12 f_{R_s}''\big)(U_v)\,\mathrm dv .
 \end{aligned}
\]
Since \(0\le\kappa(v)+\Delta-v\le\Delta\), Doob's inequality,
the It\^o isometry and \eqref{retro:drift} give
\[
 \Big(\E\big[\max_{k\le m}|D_k^m|^2\mid\mathcal F_s\big]\Big)^{1/2}
 \le C\Delta\big\{L_{R_s} r+r^2[L_{R_s}(R_s+R_s^{-1})+R_s^{-3}]\big\}.
\]
The discrete Gronwall inequality yields
\(\max_{k\le m}|U_{v_k}-U_k^m|
 \le\ee^{L_{R_s} r^2}\max_{k\le m}|D_k^m|\).
Applying Cauchy--Schwarz to the difference of squares gives
\begin{equation}\label{eq:local_bound_firstevent}
 \begin{aligned}
 \E[|U_{r^2}^2-P_m|\mid\mathcal F_s]
 &\le CR_s\Delta\big\{L_{R_s} r+r^2[L_{R_s}(R_s+R_s^{-1})+R_s^{-3}]\big\}\\
 &\le\frac{Cr^3}{m}\big[R_s+R_s^{-1}+r(R_s^2+2+2R_s^{-2})\big]
 \le\frac{C}{m}B(R_s,r).
 \end{aligned}
\end{equation}
On the first event, \(X_t=U_{r^2}^2\).

Now consider \(\mathcal L_I\cap\{m_*\le1,\ R_s\le Ar/2\}\).
Here \(m=1\). The moment equations for \(X\) give
\[
 \E[X_{s+v}\mid\mathcal F_s]\le R_s^2+d\,v,\qquad
 \E[X_t^2\mid\mathcal F_s]
 \le R_s^4+(2d+4)\int_0^{r^2}(R_s^2+d\,v)\,\mathrm dv\le C(R_s^2+r^2)^2.
\]
Also \(\E[P_1^2\mid\mathcal F_s]\le C(R_s^2+r^2)^2\), since
\(P_1=0\) for \(R_s<r\) and \(P_1=(R_s+B_{r^2}^s+r^2 f_{R_s}(R_s))^2\)
otherwise.
Since \(B^s\) is independent of \(\mathcal F_s\) and
\(M\le r^{-1}\sup_{v\le r^2}|B_v^s|\), the reflection principle gives
\[
 \Pp(R_s\le Ar/2\mid\mathcal F_s)
 =\Pp\!\left(M\ge\frac{R_s}{4\ee^{b/2}r}-2
                    \,\middle|\,\mathcal F_s\right)
 \le C\exp(-c R_s^2/r^2).
\]
Cauchy--Schwarz yields
\begin{equation}\label{eq:local_bound_secondevent}
 \E[\ind_{\{R_s\le Ar/2\}}(X_t+P_1)\mid\mathcal F_s]
 \le C(R_s^2+r^2)\exp(-c R_s^2/r^2)\le C B(R_s,r),
\end{equation}
using \((1+a^2)\ee^{-ca^2}\le C/(1\vee a)\) for \(a\ge0\).
Since \(\{m_*\le1\}\in\mathcal F_s\) and \(m=1\) there, the
second contribution is at most \(C B(R_s,r)/m\).
Adding \eqref{eq:local_bound_firstevent} and \eqref{eq:local_bound_secondevent} proves \eqref{retro:local-error}.
\end{proof}

\subsubsection[Replacing the Brownian bridges one interval at a time]
  {Replacing the Brownian bridges one interval at a time}
Whether a candidate interval \(I=[s,t]\) is retained as a
leaf may depend on Brownian increments after \(t\).
Lemma~\ref{retro:local}, however, provides a local error bound
for each fixed interval conditional on \(\mathcal F_s\).
To apply this lemma, we replace the Brownian bridges one leaf
at a time and derive an error bound that does not depend on
the outcome of the future test.

Fix a deterministic enumeration \(I_1,\ldots,I_q\) of
\(\bigcup_{j=0}^{j_h}\mathcal I_j\), where \(q=\sum_{j=0}^{j_h}4^j\).
Let \(\mathcal O=\{u_0,\ldots,u_N\}\) consist of zero and all
observation times. Starting with \(W^{(0)}=W\), set
\[
 W^{(k)}_v=
 \begin{cases}
 W'_v,&\text{if \(I_k\) is a leaf and \(v\in I_k\setminus\mathcal O\)},\\
 W^{(k-1)}_v,&\text{otherwise},
 \end{cases}
 \qquad 1\le k\le q.
\]
Since the leaves cover \([0,1]\) and \(W=W'\) on \(\mathcal O\),
we have \(W^{(q)}=W'\). To obtain \(W^{(k)}\) from \(W\), we replace
a \(\mathcal D_{\rm obs}\)-measurable selection of bridges between consecutive
observations. By Lemma~\ref{retro:kernel}, each \(W^{(k)}\)
preserves the observation record and satisfies
\[
 \mathcal L(W^{(k)}\mid\mathcal D_{\rm obs})=\mathcal L(W\mid\mathcal D_{\rm obs}),
 \qquad W^{(k)}\stackrel{\rm law}{=}W.
\]

For \(I=I_k=[s,t]\), write \(W^{[1]}=W^{(k-1)}\) and \(W^{[2]}=W^{(k)}\).
Superscripts \([1]\) and \([2]\) refer to these two paths.
If \(I\) is not a leaf, \(W^{[1]}=W^{[2]}\) everywhere.
On a leaf, the common past and observed grid give
\[
 \begin{aligned}
 W^{[1]}&=W^{[2]}\quad\text{on }[0,s]\cup[t,1],\\
 R_s^{[1]}&=R_s^{[2]},\qquad m_*^{[1]}=m_*^{[2]},\qquad m^{[1]}=m^{[2]}=m,\\
 W^{[1]}_{s+ir^2/m}&=W^{[2]}_{s+ir^2/m}\quad(0\le i\le m),
 \qquad P_m^{[1]}=P_m^{[2]}.
 \end{aligned}
\]
Telescoping
over \(k\) and applying the triangle inequality, we obtain
\begin{equation}\label{eq:W_Wprime_bound_sperate}
 \E|X_1(W)-X_1(W')|
 \le\sum_{j=0}^{j_h}\sum_{I\in\mathcal I_j}\E|X_1^{[1]}-X_1^{[2]}|.
\end{equation}
For each \(I\), set \(\mathcal H=\mathcal H_I^{[1]}\cap\mathcal H_I^{[2]}\),
where \(\mathcal H_I^{[a]}=\mathcal L_I^{[a]}\cap\mathcal R_I^{[a]}\ (a=1,2)\) in \eqref{retro:osc}.
The sum on the right equals \(J_1+J_2\), with
\[
 J_1=\sum_{j=0}^{j_h}\sum_{I\in\mathcal I_j}
 \E[\ind_{\mathcal H^c}|X_1^{[1]}-X_1^{[2]}|],\qquad
 J_2=\sum_{j=0}^{j_h}\sum_{I\in\mathcal I_j}
 \E[\ind_{\mathcal H}|X_1^{[1]}-X_1^{[2]}|].
\]

To bound \(J_1\), note that \eqref{retro:bad} gives
\(\Pp(\mathcal H^c)\le2\varepsilon_h\) for each \(I\).
Since \(\E|X_1^{[a]}|^2=\E X_1^2<\infty\), Cauchy--Schwarz yields
\begin{equation}\label{retro:exception}
 \E[\ind_{\mathcal H^c}|X_1^{[1]}-X_1^{[2]}|]
 \le C\sqrt{\varepsilon_h}\le C h^{20+20/d}.
\end{equation}
By \eqref{retro:depth}, \(J_1\le Cq h^{20+20/d}\le C h^{20+16/d}\).

We next estimate \(J_2\). Suppose that \(\mathcal H\) holds
and \(I\) is a tested leaf, so that \(F_I^c\) holds.
Both paths share \(R_s\) and the quantities \(M,A,D_0\)
in \eqref{retro:amplitude}. If \(R_s\le Ar/2\), the first
assertion of Lemma~\ref{retro:hit} gives
\[
 \max(R_t^{[1]},R_t^{[2]})<D_0.
\]
Since \(\mathcal R_I^{[a]}\cap F_I^c\) holds for \(a=1,2\), the second
assertion of the same lemma yields
\[
 \tau_t^{[a]}:=\inf\{v\ge t:X_v^{[a]}=0\}\le1.
\]
Let \(X^{t,0}\) be the solution from zero at \(t\) driven by
the common future increments. In each marginal's Brownian
filtration, comparison gives \(0\le X_v^{t,0}\le X_v^{[a]}\)
for \(t\le v\le1\). Hence \(X_{\tau_t^{[a]}}^{t,0}=X_{\tau_t^{[a]}}^{[a]}=0\).
Pathwise uniqueness in the same filtration gives
\(X_v^{[a]}=X_v^{t,0}\) for \(\tau_t^{[a]}\le v\le1\), so
\(X_1^{[1]}=X_1^{t,0}=X_1^{[2]}\).

To handle the remaining cases, let \(\widetilde X_1\) denote, for
each path, the terminal value of the solution started from \(P_m\)
at \(t\) with the same future increments. Since \(P_m\) is integrable and
\(\mathcal F_t\)-measurable, comparison and the conditional mean give
\begin{equation}\label{retro:transport}
 \E[|X_1-\widetilde X_1|\mid\mathcal F_t]
 =\big|(q_{1-t}X_t+d\gamma_{1-t})-
       (q_{1-t}P_m+d\gamma_{1-t})\big|
 =q_{1-t}|X_t-P_m|.
\end{equation}
Since both paths share \(P_m\) and the increments after \(t\),
\(\widetilde X_1^{[1]}=\widetilde X_1^{[2]}\) almost surely.

On \(\mathcal H\), a nonzero terminal difference can occur only
on a tested leaf with \(R_s>Ar/2\) or on an untested leaf.
In either case both events \(E_I^{[1]},E_I^{[2]}\) in \eqref{retro:keep} hold.
Indeed, \(m_*\le1\) on untested leaves, even if \(A^{[1]}\ne A^{[2]}\).
The triangle inequality now gives
\begin{equation}\label{retro:drop}
 \ind_{\mathcal H}|X_1^{[1]}-X_1^{[2]}|
 \le\sum_{a=1}^{2}\ind_{E_I^{[a]}}
                        |X_1^{[a]}-\widetilde X_1^{[a]}|.
\end{equation}
Each summand depends on a single path and no longer involves
the future test. Since \(E_I\in\mathcal F_t\), we can condition
first at \(t\) in \eqref{retro:transport} and then at \(s\) in
\eqref{retro:local-error}. For either marginal this gives
\[
 \E[\ind_{E_I}|X_1-\widetilde X_1|]
 =q_{1-t}\E[\ind_{E_I}|X_t-P_m|]\le C\E[B(R_s,r)/m].
\]
By \eqref{retro:mesh}, \(m\ge m_*\), so Lemma~\ref{retro:filter}
yields
\[
 \begin{aligned}
 \E[B(R_s,r)/m]
 &\le h r^{-d}\big(J^{-2}\E B(R_s,r)
              +J^6\E[\ind_{G_I^c}B(R_s,r)]\big)\\
 &\le C h r^2(J^{-2}+J^{-4}).
 \end{aligned}
\]
Summing \eqref{retro:drop} and using \(|\mathcal I_j|=r^{-2}\), we obtain
\[
 J_2\le Ch\sum_{j=0}^{j_h}|\mathcal I_j|r^2(J^{-2}+J^{-4})
 \le Ch\sum_{J\ge1}(J^{-2}+J^{-4})\le Ch.
\]
Thus \(\mathrm{II}\le J_1+J_2\le Ch\). Together with
\eqref{retro:internal}, this gives
\[
 \E|X_1(W)-\widehat X_1^{(h)}|\le\mathrm{I}+\mathrm{II}\le Ch.
\]
The observation bound in Section~\ref{retro:cost} completes the
proof of Proposition~\ref{retro:pair}.

\appendix
\section{Proofs of the equidistant error bounds}\label{eqapp:sec}
In the proofs of Propositions~\ref{eqapp:prop-upper}
and~\ref{eqapp:prop-lower}, we use the grid \(t_k=k/n\), \(0\le k\le n\),
with \(n\ge2\) and \(h=1/n\).

\subsection{Error of the explicit grid scheme}\label{eqapp:upper}
To prove Proposition~\ref{eqapp:prop-upper}, we compare \(X\) with a
continuous interpolation of \eqref{eqapp:scheme}.

For \(0\le k<n\) and \(t_k\le s\le t_{k+1}\), put
\[
 \bar Y_s=q_{s-t_k}\big(\sqrt{Y_k}+W_s-W_{t_k}\big)^2
 +(d-1)\gamma_{s-t_k},\qquad D_s=X_s-\bar Y_s .
\]
The process \(\bar Y\) is well defined and continuous on \([0,1]\). In particular, \(D_0=0\) and \(D_1=X_1-Y_n\).

\begin{proof}[Proof of Proposition~\ref{eqapp:prop-upper}]
\smallskip\noindent\textbf{Step 1: an It\^o estimate for \(D\).}
For \(s\in[t_k,t_{k+1})\), put \(u=s-t_k\) and
\(L_s=\sqrt{Y_k}+W_s-W_{t_k}\). By It\^o's formula and
\eqref{eq:sde}, we have on \([t_k,t_{k+1}]\)
\begin{equation}\label{eqapp:dD}
 \mathrm dD_s=\big(-bD_s+1-q_u\big)\,\mathrm ds+2\big(\sqrt{X_s}-q_uL_s\big)\,\mathrm dW_s .
\end{equation}

Let \(\psi\) be a smooth symmetric probability density supported in
\([-1,1]\). We use a Yamada--Watanabe type smoothing of the absolute value. Let
\(\phi\) be the convolution of the absolute value with
\(h^{-1}\psi(\cdot/h)\). Then
\(\phi\) is convex and we have
\[
 \big|\phi(v)-|v|\big|\le h,\qquad v\phi'(v)\ge0,\qquad |\phi'|\le1,
 \qquad 0\le\phi''(v)\le Ch^{-1}\ind_{\{|v|\le h\}} .
\]
By \eqref{eqapp:dD} and It\^o's formula on each grid interval,
\[
 \E\phi(D_1)=\phi(0)
 +\E\int_0^1\phi'(D_s)\big(-bD_s+1-q_u\big)\,\mathrm ds
 +2\E\int_0^1\phi''(D_s)\big|\sqrt{X_s}-q_uL_s\big|^2\,\mathrm ds ,
\]
where the stochastic integral has mean zero. To see this, note that
\(|\phi'|\le1\) and that \(\E X_s\) is bounded. Moreover, we have
\(\E[Y_{k+1}\mid Y_k]\le Y_k+dh\) by \eqref{eqapp:scheme}, and hence
\(\E L_s^2=\E Y_k+u\le x_0+dt_{k}+u\).

In the drift term, \(\phi'(D_s)D_s\ge0\) and \(0\le1-q_u\le bh\).
Since moreover \(\phi(0)\le h\) and \(|v|\le\phi(v)+h\), we obtain
\begin{equation}\label{eqapp:ito}
 \E|D_1|\le Ch+
 \frac Ch \int_0^1\E\Big[
 \ind_{\{|D_s|\le h\}}\big|\sqrt{X_s}-q_uL_s\big|^2\Big]\,\mathrm ds .
\end{equation}

\smallskip\noindent\textbf{Step 2: the event \(\{L_s\ge0\}\).}
Recall the small-state bound \eqref{eq:smallstate},
\begin{equation}\label{eqapp:small}
 \Pp(X_s\le z)\le \ee\left(\frac{z}{z+2\gamma_s}\right)^\nu
 \exp\!\left(-\frac{q_s x_0}{z+2\gamma_s}\right)\le C z^\nu ,
 \qquad 0<z\le1,\quad 0\le s\le1 .
\end{equation}
Suppose that \(|D_s|\le h\) and \(L_s\ge0\). Then
\(|X_s-q_uL_s^2|\le|D_s|+(d-1)\gamma_u\le dh\), and we write
\[
 \sqrt{X_s}-q_uL_s
 =\Big(\sqrt{X_s}-\sqrt{q_uL_s^2}\Big)+\big(\sqrt{q_u}-q_u\big)L_s .
\]
If \(X_s\le h\), the first term satisfies
\(|\sqrt{X_s}-\sqrt{q_uL_s^2}|^2\le|X_s-q_uL_s^2|\le dh\). If
\(X_s>h\), it satisfies
\(|\sqrt{X_s}-\sqrt{q_uL_s^2}|^2\le|X_s-q_uL_s^2|^2/X_s\le d^2h^2/X_s\).
In both cases, the square of the first term is at most
\(Ch^2/(X_s\vee h)\). The second term is of order \(h\). Indeed, \(|\sqrt{q_u}-q_u|\le bh\)
and \(q_1L_s^2\le q_uL_s^2\le X_s+dh\), so its square is at most
\(Ch^2(1+X_s)\). Combining the bounds for the two terms, we obtain
\[
\big|\sqrt{X_s}-q_uL_s\big|^2\le
C\left(\frac{h^2}{X_s\vee h}+h^2(1+X_s)\right).
\]
The random variable \(1/(X_s\vee h)\) takes values in \((0,1/h]\), and
it exceeds a level \(t<1/h\) exactly when \(X_s<1/t\). On \([1,1/h]\),
the bound \eqref{eqapp:small} gives \(\Pp(X_s<1/t)\le Ct^{-\nu}\).
Therefore
\[
 \E\frac{h^2}{X_s\vee h}
 =h^2\int_0^{1/h}\Pp(X_s<1/t)\,\mathrm dt
 \le h^2+Ch^2\int_1^{1/h}t^{-\nu}\,\mathrm dt .
\]
Since \(\E X_s\) is bounded, it follows that
\begin{equation}\label{eqapp:pos}
 \E\Big[\ind_{\{|D_s|\le h,\,L_s\ge0\}}
       \big|\sqrt{X_s}-q_uL_s\big|^2\Big]
 \le Ch^2+Ch^2\int_1^{1/h}t^{-\nu}\,\mathrm dt .
\end{equation}

\smallskip\noindent\textbf{Step 3: the event \(\{L_s<0\}\).}
Suppose that \(|D_s|\le h\) and \(L_s<0\). The second condition means
that \(\sqrt{Y_k}<-(W_s-W_{t_k})\), so that \(|L_s|\le|W_s-W_{t_k}|\).
Together with the first condition, this gives
\(X_s\le dh+|W_s-W_{t_k}|^2\) and
\begin{equation}\label{eqapp:negsize}
	\big|\sqrt{X_s}-q_uL_s\big|^2\le2X_s+2L_s^2
	\le C\big(h+|W_s-W_{t_k}|^2\big).
\end{equation}

On this event, \(X_{t_k}\) is small as well. Consider the solution of
\eqref{eq:sde} with \(d=1\) on \([t_k,s]\) that starts at \(X_{t_k}\) and
is driven by the same Brownian motion. Since \(d\ge1\), it stays below
\(X\). Its square root is a reflected Ornstein--Uhlenbeck process
\cite[Proposition~2.1]{HH17}, that is, an Ornstein--Uhlenbeck process
plus a nonnegative regulator term. It follows that
\[
\sqrt{X_s}\ge \ee^{-bu/2}\sqrt{X_{t_k}}
+\int_{t_k}^s \ee^{-b(s-v)/2}\,\mathrm dW_v ,
\]
and together with the bound on \(X_s\) above we get \(X_{t_k}\le CQ_s\)
on our event, with
\[
Q_s=h+|W_s-W_{t_k}|^2
+\Big|\int_{t_k}^s \ee^{-b(s-v)/2}\,\mathrm dW_v\Big|^2 .
\]
The random variable \(Q_s\) depends only on the Brownian increments
after \(t_k\), so it is independent of \(X_{t_k}\). The small-state
bound \eqref{eqapp:small} and the trivial bound \(\Pp(\cdot)\le1\)
together give \(\Pp(X_{t_k}\le z)\le Cz^\nu\) for every positive \(z\). We also
note that the right-hand side of \eqref{eqapp:negsize} is at most
\(CQ_s\). Conditioning on \(Q_s\), we obtain
\begin{equation}\label{eqapp:neg}
	\E\Big[\ind_{\{|D_s|\le h,\,L_s<0\}}
	\big|\sqrt{X_s}-q_uL_s\big|^2\Big]
	\le C\E\big[Q_s\,\Pp(X_{t_k}\le CQ_s\mid Q_s)\big]
	\le C\E Q_s^{1+\nu}\le Ch^{1+\nu}.
\end{equation}
In the last step we used that \(W_s-W_{t_k}\) and the stochastic
integral in \(Q_s\) are centered Gaussian random variables with
variance at most \(h\).

\smallskip\noindent\textbf{Step 4: conclusion.}
Inserting \eqref{eqapp:pos} and \eqref{eqapp:neg} into
\eqref{eqapp:ito}, we obtain
\[
\E|X_1-Y_n|\le Ch+Ch^\nu+Ch\int_1^{1/h}t^{-\nu}\,\mathrm dt ,
\]
and the proposition follows from
\[
\int_1^{1/h}t^{-\nu}\,\mathrm dt\le
\begin{cases}
	h^{\nu-1}/(1-\nu), & 1/2\le\nu<1,\\
	\log n, & \nu=1,\\
	1/(\nu-1), & \nu>1.
\end{cases}
\]
\end{proof}

\subsection{Reduction to the bridge sensitivity}\label{eqapp:bridge}
In this section and the next, we prove
Proposition~\ref{eqapp:prop-lower}. Throughout, we assume that \(n\) is
even, so that \(1/2\) is a grid point. For \(\nu=1\) we have \(d=2\),
and zero is inaccessible for \(X\) \cite{F51,CIR85}. This allows us to
work with the radius \(R=\sqrt X\). Let
\[
f(r)=\frac1{2r}-\frac{br}2,\qquad r>0 .
\]
By It\^o's formula, the radius satisfies
\[
\mathrm dR_t=f(R_t)\,\mathrm dt+\mathrm dW_t .
\]
Let \(\mathcal H\) be the \(\sigma\)-field generated by
\(\xi\), \((W_t)_{0\le t\le1/2}\) and the grid values
\(W_{t_{n/2}},\ldots,W_{t_n}\). On \([1/2,1]\), let \(\bar W\) be the
linear interpolation of these grid values. We define \(\bar R\) on
\([1/2,1]\) as the solution of the equation for \(R\) driven by
\(\bar W\):
\[
\bar R_s=R_{1/2}+\int_{1/2}^s f\big(\bar R_t\big)\,\mathrm dt
+\bar W_s-W_{1/2},\qquad 1/2\le s\le1 .
\]
 On each grid interval, \(\bar W\) has constant slope, so \(\bar R\)
solves an ordinary differential equation there, and this equation keeps
\(\bar R\) positive because \(f(0+)=+\infty\). We also note that \(\bar R\) is \(\mathcal H\)-measurable.

For a positive continuous path \(r\) on \([1/2,1]\), we define
\begin{equation}\label{eqapp:weight}
	w_r(s)=2r(1)(-f'(r(s)))
	\exp\!\left(\int_s^1 f'(r(t))\,\mathrm dt\right),
	\qquad K(r)=\|w_r\|_{L^2(1/2,1)}.
\end{equation}
The weight \(w_r\) is positive since \(f'<0\). It describes
the first-order change in the squared terminal value under
perturbations of the driving path that vanish at the grid
points (see \eqref{eqapp:deriv}).

Set \(\rho=h^{1/12}\) and \(\delta=h^{1/3}\). We define
\[
A_n=\Big\{2\rho\le\bar R\le M\text{ on }[1/2,1],\
\max_{n/2\le k<n}|W_{t_{k+1}}-W_{t_k}|\le\delta\Big\}
\in\mathcal H,
\]
where \(M>0\) will be chosen in the proof of
Proposition~\ref{eqapp:prop-lower}.

\begin{lemma}\label{eqapp:comparison}
Let \(F:\R\to\R\) be globally Lipschitz and nonincreasing.
Fix \(x\in\R\) and two continuous paths \(\omega_1,\omega_2\)
on \([1/2,1]\) with \(\omega_1(1/2)=\omega_2(1/2)=0\).
Then the solutions of
\[
r_i(s)=x+\int_{1/2}^s F\big(r_i(t)\big)\,\mathrm dt+\omega_i(s),
\qquad 1/2\le s\le1,\quad i=1,2,
\]
satisfy \(\|r_1-r_2\|_\infty\le2\|\omega_1-\omega_2\|_\infty\).
\end{lemma}

\begin{proof}
	Put \(m=\|\omega_1-\omega_2\|_\infty\) and \(y=r_1-r_2-(\omega_1-\omega_2)\). The function
	\(y\) is absolutely continuous with \(y(1/2)=0\) and
	\(y'=F(r_1)-F(r_2)\). On the set \(\{y>m\}\) we have \(r_1>r_2\), and
	\(y'\le0\) because \(F\) is nonincreasing. Since \(y\) starts at \(0\),
	it never exceeds \(m\). The same argument gives \(y\ge-m\), and we
	obtain \(|r_1-r_2|\le|y|+m\le2m\).
\end{proof}

\begin{lemma}\label{eqapp:reflect-lemma}
	There exist constants \(c>0\) and \(n_0\in\mathbb N\),
	depending on \(M\), such that
	\begin{equation}\label{eqapp:reflect}
		\eqe\ge ch\,\E\big[\ind_{A_n}K(\bar R)\big],
		\qquad n\ge n_0 .
	\end{equation}
\end{lemma}

\begin{proof}
	We denote by \(I_k=[t_k,t_{k+1}]\) the grid intervals in \([1/2,1]\),
	and by \(B=W-\bar W\) the residual on \([1/2,1]\). Conditionally on
	\(\mathcal H\), the restrictions of \(B\) to the intervals \(I_k\) are independent
	Brownian bridges since \(\xi\) is independent of \(W\). Throughout the proof, we work on \(A_n\) and
	write \(w=w_{\bar R}\).
	
	\smallskip\noindent\textbf{Step 1: a decomposition of the terminal value.}
	Let \(D=\{\|B\|_\infty\le\delta\}\), and replace \(f\) by the globally
	Lipschitz and nonincreasing drift
	\[
	f_\rho(x)=\begin{cases}
		f(\rho)+f'(\rho)(x-\rho), & x<\rho,\\
		f(x), & x\ge\rho .
	\end{cases}
	\]
	Let \(z\) be a continuous path on \([1/2,1]\) that vanishes at the grid
	points, and let \(r_z\) be the solution of
	\[
	r_z(s)=R_{1/2}+\int_{1/2}^s f_\rho(r_z(t))\,\mathrm dt
	+\bar W_s-W_{1/2}+z(s),\qquad 1/2\le s\le1 .
	\] 
On \(A_n\) we have \(\bar R\ge2\rho\), so \(r_0=\bar R\). Since \(\delta/\rho=h^{1/4}\), we may assume
that \(2\delta<\rho\). For \(\|z\|_\infty\le\delta\), Lemma~\ref{eqapp:comparison} gives
\begin{equation}\label{eqapp:rz-close}
	\|r_z-\bar R\|_\infty\le2\delta<\rho,\qquad
	\inf_{1/2\le s\le1}r_z(s)>\rho ,
\end{equation}
and so \(r_B=R\) on \(D\) by uniqueness.
	
	Let \(v\) be another continuous path vanishing at the grid points.
	As \(f_\rho'\) is continuous and bounded, differentiation
	with respect to \(u\) at \(u=0\) gives
	\[
	\begin{aligned}
		\left.\frac{\partial}{\partial u}r_{z+uv}(s)\right|_{u=0}
		&=v(s)+\int_{1/2}^s f_\rho'(r_z(t))
		\left.\partial_u r_{z+uv}(t)\right|_{u=0}\,\mathrm dt\\
		&=v(s)+\int_{1/2}^s f'(r_z(t))
		\left.\partial_u r_{z+uv}(t)\right|_{u=0}\,\mathrm dt
		=:\eta(s),
	\end{aligned}
	\]
	Applying the variation formula to \(\eta-v\)
	and using \(v(1)=0\), we obtain 
	\[
	\eta(1)=\int_{1/2}^1 f'(r_z(s))
	\exp\!\left(\int_s^1 f'(r_z(t))\,\mathrm dt\right)v(s)\,\mathrm ds ,
	\]
	which, together with \eqref{eqapp:weight}, yields
\begin{equation}\label{eqapp:deriv}
	\left.\frac{\mathrm d}{\mathrm du}r_{z+uv}(1)^2\right|_{u=0}
	=2r_z(1)\eta(1)
	=-\int_{1/2}^1 w_{r_z}(s)v(s)\,\mathrm ds .
\end{equation}
At \(z=0\) we have \(r_0=\bar R\), so this derivative equals
\(-\int_{1/2}^1 w(s)v(s)\,\mathrm ds=:-L(v)\).
	
	For \(x\ge\rho\) we have \(f''(x)=x^{-3}\le\rho^{-3}\) and
	\(|(\log(-f'))'(x)|\le2/\rho\). Taking logarithms in
	\eqref{eqapp:weight} and applying the mean value theorem, we have
	\begin{equation}\label{eqapp:logweight}
		\|\log(w_r/w_{\tilde r})\|_\infty
		\le C(\rho^{-1}+\rho^{-3})\|r-\tilde r\|_\infty
	\end{equation}
	for any two continuous paths \(r,\tilde r\ge\rho\) on \([1/2,1]\).
	For \(\|z\|_\infty\le\delta\), the above estimate and
	\eqref{eqapp:rz-close} give
	\[
	\|\log(w_{r_z}/w)\|_\infty\le C\rho^{-3}\delta=Ch^{1/12},
	\]
so that \(|w_{r_z}-w|\le Ch^{1/12}w\). Let \(G(z)=r_z(1)^2-\bar R_1^2+L(z)\) denote the remainder.
On \(D\) we have \(r_B=R\), and hence
\begin{equation}\label{eqapp:decomp}
	X_1=\bar R_1^2-L(B)+G(B).
\end{equation}
To estimate the change in \(G\) when a single bridge is replaced,
let \(z=\tilde z\) on \([1/2,1]\setminus I_k\) and
\(\|z\|_\infty\vee\|\tilde z\|_\infty\le\delta\). Then \(z_u=z+u(\tilde z-z)\) satisfies
the same bound for \(u\in[0,1]\). Integrating \eqref{eqapp:deriv}
along this segment and using the above estimate, we obtain
	\begin{equation}\label{eqapp:one-bridge}
		\begin{aligned}
			|G(\tilde z)-G(z)|
			&=\left|\int_0^1\int_{I_k}
			\big(w(s)-w_{r_{z_u}}(s)\big)
			\big(\tilde z(s)-z(s)\big)\,\mathrm ds\,\mathrm du\right|\\
			&\le Ch^{1/12}\int_{I_k}w(s)|\tilde z(s)-z(s)|\,\mathrm ds .
		\end{aligned}
	\end{equation}
	
	\smallskip\noindent\textbf{Step 2: a lower bound for the linear part.}
	Given \(\mathcal H\), \(L(B)\) is centered Gaussian. For a lower
	bound on its conditional variance \(s_L^2\), we compare the maximum
	and minimum of \(w\) on each \(I_k\).
	
On \(A_n\) we have \(|W_{t_{k+1}}-W_{t_k}|\le\delta\) and
\(|f(\bar R)|\le C(\rho^{-1}+M)\), so any \(s,t\in I_k\) satisfy
\[
|\bar R_s-\bar R_t|\le\delta+Ch(\rho^{-1}+M).
\]
Together with \eqref{eqapp:weight} and \(|(\log(-f'))'(x)|\le2/x\),
we have
\[
|\log w(s)-\log w(t)|
\le C\big[\rho^{-1}\big(\delta+h(\rho^{-1}+M)\big)+h(1+\rho^{-2})\big],
\]
and the right-hand side tends to zero as \(n\to\infty\), so
\(\max_{I_k}w\le2\min_{I_k}w\) for all large \(n\).
	
	Let \(\Gamma_k\) be the covariance kernel of the bridge on \(I_k\).
	It is nonnegative, and a direct computation gives
	\(\int_{I_k^2}\Gamma_k(s,t)\,\mathrm ds\,\mathrm dt=h^3/12\). By the independence
	of the bridges,
	\[
	s_L^2=\sum_{k}\int_{I_k^2}w(s)w(t)\Gamma_k(s,t)\,\mathrm ds\,\mathrm dt
	\ge\frac{h^3}{12}\sum_{k}\min_{I_k}w^2
	\ge\frac{h^2}{48}K(\bar R)^2 .
	\]
	The maximal inequality for Brownian bridges gives
	\[
	\Pp(D^c\mid\mathcal H)\le 2n\ee^{-2\delta^2/h}=2n\ee^{-2h^{-1/3}},
	\]
which tends to zero, so \(\Pp(D\mid\mathcal H)\ge1/2\) for large \(n\).
	We write \(\E_*\) and \(\operatorname{Var}_*\) for expectation and
	variance given \(\mathcal H\) and \(D\). The event \(D\) is unchanged when
	\(B\) is replaced by \(-B\), so the conditional law of \(L(B)\) is
	still symmetric about zero. In particular, zero is a median. By
	Cauchy--Schwarz on \(D^c\),
	\begin{equation}\label{eqapp:linear-lower}
		\begin{aligned}
			\inf_{a\in\R}\E_*|L(B)-a|
			=\E_*|L(B)|
			&\ge\sqrt{2/\pi}\,s_L-\E\big[\ind_{D^c}|L(B)|\mid\mathcal H\big]\\
			&\ge\big(\sqrt{2/\pi}-\Pp(D^c\mid\mathcal H)^{1/2}\big)s_L\\
			&\ge chK(\bar R).
		\end{aligned}
	\end{equation}
	
\smallskip\noindent\textbf{Step 3: a variance bound for the remainder.}
Given \(\mathcal H\) and \(D\), the bridges remain independent, so we
can resample the bridge on \(I_k\) independently of the others and
call the resulting process \(B^{(k)}\).
	
	We have \(\E_*B_s^2\le2\E[B_s^2\mid\mathcal H]\le Ch\).
	The same bound holds for \(B_s^{(k)}\). Combining the Efron--Stein inequality with \eqref{eqapp:one-bridge} and
	the Cauchy--Schwarz inequality, we obtain
	\[
	\begin{aligned}
		2\operatorname{Var}_*G(B)
		&\le\sum_{k}\E_*|G(B)-G(B^{(k)})|^2\\
		&\le Ch^{1/6}\sum_{k}\bigg(\int_{I_k}w(s)^2\,\mathrm ds\bigg)
		\int_{I_k}\E_*|B_s-B_s^{(k)}|^2\,\mathrm ds\\
		&\le Ch^{1/6}h^2K(\bar R)^2 .
	\end{aligned}
	\]
We apply the triangle inequality to \eqref{eqapp:decomp} and obtain
	\[
	\begin{aligned}
		\inf_{a\in\R}\E_*|X_1-a|
		&\ge \inf_{a\in\R}\E_*|L(B)-a|
		-\E_*|G(B)-\E_*G(B)|\\
		&\ge chK(\bar R)-\big(\operatorname{Var}_*G(B)\big)^{1/2}\\
		&\ge (c-Ch^{1/12})hK(\bar R),
	\end{aligned}
	\]
	where we used \eqref{eqapp:linear-lower} and the above
	variance bound.
	
	Choose \(n_0\) so large that \(Ch^{1/12}\le c/2\) for all
	\(n\ge n_0\). Every equidistant approximation \(\widehat X_1\) is \(\mathcal H\)-measurable
	and \(\Pp(D\mid\mathcal H)\ge1/2\), so that
	\[
	\begin{aligned}
		\eqe
		&\ge \E\Big[\inf_{a\in\R}
		\E\big[|X_1-a|\mid\mathcal H\big]\Big]\\
		&\ge \tfrac12\E\Big[\ind_{A_n}
		\inf_{a\in\R}\E_*|X_1-a|\Big]\\
		&\ge \tfrac c4 h\,\E[\ind_{A_n}K(\bar R)],
	\end{aligned}
	\]
	which proves \eqref{eqapp:reflect}.
\end{proof}

\subsection{The tail of the bridge sensitivity}\label{eqapp:tail}
By Lemma~\ref{eqapp:reflect-lemma}, it remains to show that
\(\E[\ind_{A_n}K(\bar R)]\ge c\log n\) for all large even \(n\). We
first prove a tail bound for \(K(R)\).

\begin{lemma}\label{eqapp:tail-lemma}
There exist constants \(\lambda_1,c_1,c,M_0>0\) and \(\ell_0\in\mathbb N\)
such that, for every integer \(\ell\ge \ell_0\),
\begin{equation}\label{eqapp:ktail}
 \Pp\Big(K(R)\ge c_1\ee^{\ell},\
 \ee^{-\lambda_1\ell}\le R_s\le M_0\ \ (1/2\le s\le1)\Big)\ge c\,\ee^{-\ell}.
\end{equation}
\end{lemma}

\begin{proof}
\smallskip\noindent\textbf{Step 1: a time reversal.}
For \(d=2\), the CIR transition density is
\[
 p_t(x,z)=\frac{1}{2\gamma_t}
 \exp\!\left(-\frac{q_tx+z}{2\gamma_t}\right)
 I_0\!\left(\frac{\sqrt{q_txz}}{\gamma_t}\right),\qquad t,x,z>0,
\]
where \(I_0(a)=\sum_{m\ge0}(a^2/4)^m/(m!)^2\) is the modified Bessel
function of order zero.  Since \(b\gamma_t=1-q_t\), the density
\(\pi(z)=(b/2)\ee^{-bz/2}\) satisfies
\(\pi(x)p_t(x,z)=\pi(z)p_t(z,x)\). Hence the CIR process \(Z\) started
with density \(\pi\) is stationary and reversible. On \([1/2,1]\), the
law of \(X\) differs from that of \(Z\) only through the initial
density \(p_{1/2}(x_0,\cdot)\). Reversing time, we obtain for every
measurable set \(\Gamma\) of paths on \([1/2,1]\)
\begin{equation}\label{eqapp:reverse}
 \Pp\big((R_s)_{1/2\le s\le1}\in\Gamma\big)
 =\E\left[\frac{p_{1/2}(x_0,Z_{1/2})}{\pi(Z_{1/2})}\,
 \ind_{\{\widehat R\in\Gamma\}}\right],
 \qquad \widehat R_s=\sqrt{Z_{1-s}} .
\end{equation}
Since \(I_0\ge1\), for every \(M_0>0\) there is \(c(M_0)>0\) with
\begin{equation}\label{eqapp:ratio}
 p_{1/2}(x_0,z)\ge c(M_0)\,\pi(z),\qquad 0<z\le M_0^2 .
\end{equation}

\smallskip\noindent\textbf{Step 2: a time change.}
Fix \(r>0\) and condition on \(Z_0=r^2\). Let \(\widetilde W\) denote
the Brownian motion driving \(Z\) on \([0,\infty)\) and
\((\widetilde{\mathcal F}_t)\) its usual filtration. It\^o's formula gives
\[
\log\sqrt{Z_t}-\log r+\frac{bt}{2}
=\int_0^t Z_s^{-1/2}\,\mathrm d\widetilde W_s=:M_t^{\log},
\]
so that \(\langle M^{\log}\rangle_t=\Lambda_t:=\int_0^t Z_s^{-1}\,\mathrm ds\).
The continuous local martingale \(M^{\log}\) converges to a finite limit
almost surely on \(\{\Lambda_\infty<\infty\}\). This would imply
\(Z_t\to0\) as \(t\to\infty\) since \(b>0\), contrary to
\(\int_0^\infty Z_s^{-1}\,\mathrm ds<\infty\). It follows that
\(\Lambda_t\to\infty\) almost surely. 

Let \(\tau_c(v)\), \(v\ge0\), denote
the inverse of the strictly increasing function \(t\mapsto\Lambda_t\).
The Dambis--Dubins--Schwarz theorem implies that \(\beta_v=M^{\log}_{\tau_c(v)}\) is
a Brownian motion with respect to \((\widetilde{\mathcal F}_{\tau_c(v)})_{v\ge0}\). We
then have
\begin{equation}\label{eqapp:timechange}
	\sqrt{Z_{\tau_c(v)}}=r\,\ee^{\beta_v-b\tau_c(v)/2},\qquad
	\tau_c(v)=\frac1b\log\!\left(1+br^2\int_0^v\ee^{2\beta_\vartheta}\,\mathrm d\vartheta\right).
\end{equation}
To see the second identity, note that \(\tau_c'(v)=Z_{\tau_c(v)}\) and
hence \(\frac{\mathrm d}{\mathrm dv}\ee^{b\tau_c(v)}=br^2\ee^{2\beta_v}\).

We have \(\widehat R_{1-u}=\sqrt{Z_u}\) for \(0\le u\le1/2\), so that
\(-2f'(\widehat R_{1-u})=Z_u^{-1}+b\). It follows from
\eqref{eqapp:weight} that
\[
w_{\widehat R}(1-u)
=r\left(\frac1{Z_u}+b\right)\ee^{-(\Lambda_u+bu)/2}
\ge\frac r{Z_u}\ee^{-(\Lambda_u+bu)/2}.
\]
Let \(v\ge0\) satisfy \(\tau_c(v)\le1/2\). The above bound on
\(w_{\widehat R}\) and the change of variables \(\vartheta=\Lambda_u\) give
\begin{equation}\label{eqapp:clock}
	\begin{aligned}
		K(\widehat R)^2
		&=\int_0^{1/2}w_{\widehat R}(1-u)^2\,\mathrm du
		\ge r^2\int_0^{\tau_c(v)}\frac{\ee^{-bu-\Lambda_u}}{Z_u^2}\,\mathrm du\\
		&=\int_0^{\tau_c(v)}\ee^{-2M_u^{\log}-\Lambda_u}\,\mathrm d\Lambda_u
		=\int_0^v\ee^{-2(\beta_\vartheta+\vartheta/2)}\,\mathrm d\vartheta,
	\end{aligned}
\end{equation}
where we used \(r^2\ee^{-bu}/Z_u=\ee^{-2M_u^{\log}}\) and
\(\mathrm d\Lambda_u=Z_u^{-1}\,\mathrm du\).

\smallskip\noindent\textbf{Step 3: an event of probability of order
	\(\ee^{-\ell}\).}
Let \(\ell\ge1\) be an integer, and put \(\widetilde\beta_v=\beta_v+v/2\) and
\(\tau_\ell=\inf\{v\ge0:\widetilde\beta_v=-\ell\}\). We shall estimate the integral in
\eqref{eqapp:clock} over \([\tau_\ell,\tau_\ell+1]\).
Fix \(\kappa_1>2\) and consider the event
\[
G_\ell=\Big\{\tau_\ell\le\kappa_1 \ell,\
\sup_{0\le v\le\tau_\ell}\beta_v\le\kappa_2,\
\int_0^{\tau_\ell}\ee^{2\beta_v}\,\mathrm dv\le\kappa_3\Big\},
\]
where \(\kappa_2,\kappa_3>0\) will be chosen below.
The last two conditions give upper bounds for \(\sqrt{Z_{\tau_c(v)}}\)
and \(\tau_c(v)\) up to time \(\tau_\ell\) by \eqref{eqapp:timechange}.

We compute the probability of \(G_\ell\) on canonical path space with
coordinate process \(\beta\) and raw natural filtration
\((\mathcal B_v)\). Let \(\Pp\) denote Wiener measure and
\(\mathbb Q\) the law of Brownian motion with drift \(-1\).
Under \(\mathbb Q\), \(\beta_v/v\to-1\) and \(\widetilde\beta_v/v\to-1/2\)
almost surely as \(v\to\infty\). In particular,
\[
\lim_{\ell\to\infty}\frac{\tau_\ell}{\ell}=2,\qquad
\sup_{v\ge0}\beta_v<\infty,\qquad
\int_0^\infty\ee^{2\beta_v}\,\mathrm dv<\infty
\quad\mathbb Q\text{-a.s.}
\]
We may therefore choose \(\kappa_2\) and \(\kappa_3\) large enough
that \(\mathbb Q(G_\ell)\ge1/2\) for all sufficiently large \(\ell\).

The density of \(\Pp\) with respect to \(\mathbb Q\) on
\(\mathcal B_v\) is \(\ee^{\beta_v+v/2}=\ee^{\widetilde\beta_v}\).
A change of measure at the bounded stopping time
\(\bar\tau_\ell=\tau_\ell\wedge\kappa_1 \ell\) gives
\[
\Pp(G_\ell)=\E_{\mathbb Q}\big[\ind_{G_\ell}\ee^{\widetilde\beta_{\bar\tau_\ell}}\big]
=\ee^{-\ell}\mathbb Q(G_\ell)\ge\tfrac12\ee^{-\ell},
\]
where we used \(G_\ell\in\mathcal B_{\bar\tau_\ell}\) and \(\widetilde\beta_{\bar\tau_\ell}=-\ell\)
on \(G_\ell\).

Let \(E_\ell=\{\sup_{0\le u\le1}|\beta_{\bar\tau_\ell+u}-\beta_{\bar\tau_\ell}|\le1\}\) and
\(\alpha_0=\Pp(\sup_{0\le u\le1}|\beta_u|\le1)>0\). The strong Markov
property of \(\beta\) under \(\Pp\) yields
\(\Pp(G_\ell\cap E_\ell)=\alpha_0\Pp(G_\ell)\ge(\alpha_0/2)\ee^{-\ell}\).
On \(G_\ell\cap E_\ell\) we have \(\bar\tau_\ell=\tau_\ell\) and
\(\sup_{0\le u\le1}\widetilde\beta_{\tau_\ell+u}\le-\ell+3/2\), so that
\[
\int_0^{\bar\tau_\ell+1}\ee^{-2\widetilde\beta_v}\,\mathrm dv
\ge\int_{\tau_\ell}^{\tau_\ell+1}\ee^{-2\widetilde\beta_v}\,\mathrm dv
\ge\ee^{2\ell-3}.
\]

\smallskip\noindent\textbf{Step 4: bounds in physical time.}
We return to the Brownian motion \(\beta_v=M^{\log}_{\tau_c(v)}\) of Step~2.
The identity \(\widetilde\beta_{\Lambda_u}=M_u^{\log}+\Lambda_u/2\) gives
\[
\begin{aligned}
	\tau_a&:=\tau_c(\bar\tau_\ell)=\inf\{u\ge0:M_u^{\log}+\Lambda_u/2=-\ell
	\text{ or }\Lambda_u=\kappa_1 \ell\},\\
	\tau_b&:=\tau_c(\bar\tau_\ell+1)=\inf\{u\ge\tau_a:\Lambda_u-\Lambda_{\tau_a}=1\}.
\end{aligned}
\]
The processes \(M^{\log}\) and \(\Lambda\) are continuous and adapted,
with \(\Lambda_t\to\infty\) almost surely. It follows that
\(\tau_a\) and \(\tau_b\) are finite \((\widetilde{\mathcal F}_t)\)-stopping times.
The paths of \(M^{\log}\) and \(\Lambda\) up to \(\tau_b\) determine \(\beta\)
up to \(\Lambda_{\tau_b}=\bar\tau_\ell+1\), so that \(G_\ell\cap E_\ell\in\widetilde{\mathcal F}_{\tau_b}\).

We now work on \(G_\ell\cap E_\ell\), so that
\(\bar\tau_\ell=\tau_\ell\le\kappa_1 \ell\).
Put \(\lambda_0=1+\kappa_1/2\). We have
\(-\lambda_0 \ell\le-\ell-v/2\le\beta_v\le\kappa_2\) on \([0,\tau_\ell]\).
Moreover, \(\beta_{\tau_\ell}=-\ell-\tau_\ell/2\), so the definition of \(E_\ell\)
gives \(-\lambda_0 \ell-1\le\beta_v\le-\ell+1\) on \([\tau_\ell,\tau_\ell+1]\).
It follows from \eqref{eqapp:timechange} that
\[
\tau_b\le r^2\int_0^{\tau_\ell+1}\ee^{2\beta_v}\,\mathrm dv
\le r^2\big(\kappa_3+\ee^{2-2\ell}\big)
\le r^2(\kappa_3+1),
\]
where we used \(\log(1+x)\le x\) for \(x\ge0\).
Choose \(r_*>0\) such that \(4r_*^2(\kappa_3+1)\le1/4\) and let
\(r\in[r_*,2r_*]\). Then \(\tau_b\le1/4\), so that \eqref{eqapp:clock}
applies with \(v=\bar\tau_\ell+1\). Together with the last display of Step~3, \eqref{eqapp:clock} then gives
\[K(\widehat R)\ge\ee^{-3/2}\ee^{\ell}=:c_1\ee^{\ell}.\]
Let \(y=\sqrt{Z_{\tau_b}}\). The bounds on \(\beta\) and the first identity
in \eqref{eqapp:timechange} yield
\[
c\,\ee^{-\lambda_0 \ell}\le\sqrt{Z_u}\le M_0\quad(0\le u\le \tau_b),
\qquad c\,\ee^{-\lambda_0 \ell}\le y\le C\ee^{-\ell},
\]
where the constants \(c,C,M_0>0\) are independent of \(\ell\) and \(r\).

\smallskip\noindent\textbf{Step 5: an exit estimate near zero.}
We fix \(\lambda_1>2\lambda_0\) and choose \(r_b\in(0,1)\) such that
\(br_b^2\le1\) and \(8r_b^2\le1/6\). Step~4 then gives
\(\ee^{-\lambda_1 \ell}<y<r_b\) for all sufficiently large \(\ell\), and the
strong Markov property at \(\tau_b\) allows us to restart \(Z\) at \(y^2\).
We write \(\Pp_y\) and \(\E_y\) for the corresponding probability and
expectation.

Let \(\tau_e=\inf\{t\ge0:\sqrt{Z_t}\notin(\ee^{-\lambda_1 \ell},r_b)\}\).
We have \(2-bZ_t\ge1\) for \(t<\tau_e\), so stopping the equation
for \(Z\) at \(\tau_e\wedge t\) gives
\[\E_y[\tau_e\wedge t]\le\E_y[Z_{\tau_e\wedge t}]-y^2\le r_b^2,\]
letting \(t\to\infty\) we can obtain \(\E_y\tau_e\le r_b^2\), and hence
\(\Pp_y(\tau_e>1/8)\le8r_b^2\le1/6\).

The radius has a scale function \(\mathfrak s\) with
\(\mathfrak s'(u)=u^{-1}\ee^{bu^2/2}=u^{-1}+O(u)\) as
\(u\downarrow0\), so that \(\mathfrak s(u)=\log u+O(1)\).
The exit probability formula gives, for all sufficiently large \(\ell\),
\[
\begin{aligned}
	\Pp_y\big(\sqrt{Z_{\tau_e}}=r_b,\ \tau_e\le1/8\big)
	&\ge \Pp_y\big(\sqrt{Z_{\tau_e}}=r_b\big)-\tfrac16\\
	&=\frac{\mathfrak s(y)-\mathfrak s(\ee^{-\lambda_1 \ell})}
	{\mathfrak s(r_b)-\mathfrak s(\ee^{-\lambda_1 \ell})}
	-\frac16\\
	&\ge\frac{(\lambda_1-\lambda_0)\ell-C}{\lambda_1 \ell+C}
	-\frac16\ge\frac16,
\end{aligned}
\]
where we used \(y\ge c\ee^{-\lambda_0 \ell}\) and
\(\lambda_1>2\lambda_0\) in the last line.

Finally, consider the radius started at \(r_b\). The driving path
\(t\mapsto-tf(r_b)\) gives the constant solution \(r_b\).
The argument of Lemma~\ref{eqapp:comparison} applies up to the first
exit from \((r_b/2,2r_b)\), so that
\[
\begin{aligned}
	\alpha_1&:=\Pp_{r_b}\Big(r_b/2\le\sqrt{Z_t}\le2r_b
	\text{ for all }t\in[0,1/2]\Big)\\
	&\ge\Pp\Big(\sup_{0\le t\le1/2}|\widetilde W_t+tf(r_b)|<r_b/4\Big)>0,
\end{aligned}
\]
where the last inequality follows from the full support of Wiener measure.

\smallskip\noindent\textbf{Step 6: conclusion.}
Let \(F_\ell\) be the intersection of \(G_\ell\cap E_\ell\) with the events of
Step~5 at the stopping times \(\tau_b\) and \(\tau_b+\tau_e\). We fix
\(r\in[r_*,2r_*]\) and take \(\ell\) large. The strong Markov property and
Steps~3--5 give
\[
\Pp(F_\ell\mid Z_0=r^2)\ge\frac{\alpha_0\alpha_1}{12}\,\ee^{-\ell}.
\]
On \(F_\ell\) we have \(\tau_b+\tau_e\le3/8\) and \(K(\widehat R)\ge c_1\ee^{\ell}\).
Let \(M_0\ge 2r_b\).
The bounds of Steps~4 and~5, together with
\(c\,\ee^{-\lambda_0\ell}\ge\ee^{-\lambda_1\ell}\), then give
\[
\ee^{-\lambda_1\ell}\le\sqrt{Z_u}\le M_0,\qquad 0\le u\le1/2,
\]
on \(F_\ell\). The set \(\{r^2:r\in[r_*,2r_*]\}\) has positive
\(\pi\)-measure, and \eqref{eqapp:reverse} together with
\eqref{eqapp:ratio} on \(\{Z_{1/2}\le M_0^2\}\) yields
\eqref{eqapp:ktail}.
\end{proof}

\begin{proof}[Proof of Proposition~\ref{eqapp:prop-lower}]
Let \(\lambda_1,c_1,M_0,\ell_0\) be as in Lemma~\ref{eqapp:tail-lemma}.
We take \(M=M_0+1\) in the definition of \(A_n\) and fix
\(0<\eta<1/(12\lambda_1)\).

Let \(n\) be a sufficiently large even integer and consider
integers \(\ell\) with \(\ell_0\le \ell\le\eta\log n\). Then
\[
\frac{\ee^{-\lambda_1\ell}}{\rho}
\ge\frac{n^{-\lambda_1\eta}}{\rho}
=n^{1/12-\lambda_1\eta}\to\infty,
\qquad \frac{\delta}{\rho}=n^{-1/4}\to0.
\]
Let
\[
 \Omega_n=\Big\{
 \max_{n/2\le k<n}|W_{t_{k+1}}-W_{t_k}|\le\delta,\quad
 \sup_{1/2\le s\le1}|W_s-\bar W_s|\le\delta\Big\},
\]
we have then \(\Pp(\Omega_n^c)\le Cn\ee^{-c\delta^2/h}=Cn\ee^{-cn^{1/3}}\).

Let \(F'_\ell\) denote the event in \eqref{eqapp:ktail}.
We work on \(\Omega_n\cap F'_\ell\). Then
\(R_s\ge\ee^{-\lambda_1\ell}>\rho\) for all \(s\in[1/2,1]\).
In particular, \(R\) also solves the equation with drift \(f_\rho\)
defined in Step~1 of the proof of Lemma~\ref{eqapp:reflect-lemma}. Let \(\tilde r\) be the solution of
this equation started at \(R_{1/2}\) and driven by \(\bar W\). By
Lemma~\ref{eqapp:comparison}, \(\|R-\tilde r\|_\infty\le2\delta\).
Hence \(\tilde r>\rho\), so \(\tilde r=\bar R\), and
\[
 \|R-\bar R\|_\infty\le2\delta,\qquad
 2\rho\le\ee^{-\lambda_1\ell}-2\delta\le\bar R\le M_0+2\delta\le M
 \quad\text{on }[1/2,1].
\]
In particular, \(A_n\) holds. Since \(R\) and \(\bar R\) stay above
\(\rho\), \eqref{eqapp:logweight} gives
\(\|\log(w_R/w_{\bar R})\|_\infty=O(h^{1/12})\), and hence
\(K(\bar R)\ge K(R)/2\) for large \(n\).

Put \(z_{\ell_0-1}=0\) and \(z_\ell=c_1\ee^{\ell}/2\) for \(\ell\ge \ell_0\). By
Lemma~\ref{eqapp:tail-lemma} and the bound on \(\Pp(\Omega_n^c)\),
\[
 \Pp\big(A_n,\ K(\bar R)\ge z_\ell\big)
 \ge\Pp(F'_\ell)-\Pp(\Omega_n^c)
 \ge c\,\ee^{-\ell}-Cn\ee^{-cn^{1/3}}\ge\tfrac c2\,\ee^{-\ell},
 \qquad \ell_0\le \ell\le\eta\log n,
\]
where we used \(\ee^{-\ell}\ge n^{-\eta}\). Since
\(\ind_{A_n}K(\bar R)\ge\sum_{\ell}(z_\ell-z_{\ell-1})\ind_{\{A_n,\,K(\bar R)\ge
z_\ell\}}\), it follows that
\[
 \begin{aligned}
 \E\big[\ind_{A_n}K(\bar R)\big]
 &\ge\sum_{\ell=\ell_0}^{\lfloor\eta\log n\rfloor}(z_\ell-z_{\ell-1})\,
 \Pp\big(A_n,\ K(\bar R)\ge z_\ell\big)\\
 &\ge\sum_{\ell=\ell_0}^{\lfloor\eta\log n\rfloor}
 \frac{c_1(1-\ee^{-1})}2\,\ee^{\ell}\cdot\frac c2\,\ee^{-\ell}
 \ge c\log n .
 \end{aligned}
\]
By Lemma~\ref{eqapp:reflect-lemma}, there is an even \(n_0\) such that
\(e^{\mathrm{eq}}_{n',1}\ge c(n')^{-1}\log n'\) for all even \(n'\ge n_0\).
For arbitrary \(n\ge2\), put \(n'=n_0n\). Then \(n'\) is even and the
\(n'\)-step grid contains the \(n\)-step grid, so that
\[
 \eqe\ge e^{\mathrm{eq}}_{n',1}\ge c\,\frac{\log n'}{n'}
 \ge\frac{c}{n_0}\,\frac{\log n}{n}.
\]
\end{proof}


\begin{thebibliography}{99}

\bibitem{A13}
A.~Alfonsi (2013).
Strong order one convergence of a drift implicit Euler scheme:
Application to the CIR process.
\emph{Statist. Probab. Lett.} \textbf{83}(2), 602--607.
\href{https://doi.org/10.1016/j.spl.2012.10.034}{doi:10.1016/j.spl.2012.10.034}.

\bibitem{LTSCIR26}
\texttt{@asieke} (2026).
\href{https://lefttosolve.com/p/finance-cir-optimal-strong-rate}{Optimal strong convergence rate for the Cox--Ingersoll--Ross
process (Hefter--Jentzen conjecture)}.
\emph{Left to Solve}, 24 December.
\href{https://github.com/lefttosolve2/open-math-agents/blob/53d7ff9945492515af05ab60c99bc2979acabb64/proofs/finance-cir-optimal-strong-rate.lean}{Lean~4 proof}
of the formal statement, prepared with Claude Code
(\texttt{claude-opus-5-6}).
\href{https://github.com/lefttosolve2/open-math-agents/pull/348760}{GitHub PR~\#348760}.

\bibitem{BBD08}
A.~Berkaoui, M.~Bossy and A.~Diop (2008).
Euler scheme for SDEs with non-Lipschitz diffusion
coefficient: strong convergence.
\emph{ESAIM Probab. Stat.} \textbf{12}, 1--11.
\href{https://doi.org/10.1051/ps:2007030}{doi:10.1051/ps:2007030}.

\bibitem{BK06}
M.~Broadie and \"O.~Kaya (2006).
Exact simulation of stochastic volatility and other affine jump
diffusion processes.
\emph{Oper. Res.} \textbf{54}(2), 217--231.
\href{https://doi.org/10.1287/opre.1050.0247}{doi:10.1287/opre.1050.0247}.

\bibitem{CHH17}
J.~M.~Calvin, M.~Hefter and A.~Herzwurm (2017).
Adaptive approximation of the minimum of Brownian motion.
\emph{J. Complexity} \textbf{39}, 17--37.
\href{https://doi.org/10.1016/j.jco.2016.11.002}{doi:10.1016/j.jco.2016.11.002}.

\bibitem{CJM16}
J.-F.~Chassagneux, A.~Jacquier and I.~Mihaylov (2016).
An explicit Euler scheme with strong rate of convergence
for financial SDEs with non-Lipschitz coefficients.
\emph{SIAM J. Financial Math.} \textbf{7}(1), 993--1021.
\href{https://doi.org/10.1137/15M1017788}{doi:10.1137/15M1017788}.

\bibitem{CIR85}
J.~C.~Cox, J.~E.~Ingersoll, Jr., and S.~A.~Ross (1985).
A theory of the term structure of interest rates.
\emph{Econometrica} \textbf{53}(2), 385--407.
\href{https://doi.org/10.2307/1911242}{doi:10.2307/1911242}.

\bibitem{CR18}
A.~Cozma and C.~Reisinger (2018).
Strong convergence rates for Euler approximations to
a class of stochastic path-dependent volatility models.
\emph{SIAM J. Numer. Anal.} \textbf{56}(6), 3430--3458.
\href{https://doi.org/10.1137/17M1136754}{doi:10.1137/17M1136754}.

\bibitem{CR20}
A.~Cozma and C.~Reisinger (2020).
Strong order \(1/2\) convergence of full truncation Euler
approximations to the Cox--Ingersoll--Ross process.
\emph{IMA J. Numer. Anal.} \textbf{40}(1), 358--376.
\href{https://doi.org/10.1093/imanum/dry067}{doi:10.1093/imanum/dry067}.

\bibitem{DNS12}
S.~Dereich, A.~Neuenkirch and L.~Szpruch (2012).
An Euler-type method for the strong approximation of the
Cox--Ingersoll--Ross process.
\emph{Proc. R. Soc. A} \textbf{468}(2140), 1105--1115.
\href{https://doi.org/10.1098/rspa.2011.0505}{doi:10.1098/rspa.2011.0505}.

\bibitem{F51}
W.~Feller (1951).
Two singular diffusion problems.
\emph{Ann. of Math.} (2) \textbf{54}(1), 173--182.
\href{https://doi.org/10.2307/1969318}{doi:10.2307/1969318}.

\bibitem{GL97}
J.~G.~Gaines and T.~J.~Lyons (1997).
Variable step size control in the numerical solution of stochastic
differential equations.
\emph{SIAM J. Appl. Math.} \textbf{57}(5), 1455--1484.
\href{https://doi.org/10.1137/S0036139995286515}{doi:10.1137/S0036139995286515}.

\bibitem{HH17}
M.~Hefter and A.~Herzwurm (2017).
Optimal strong approximation of the one-dimensional squared Bessel process.
\emph{Commun. Math. Sci.} \textbf{15}(8), 2121--2141.
\href{https://doi.org/10.4310/CMS.2017.v15.n8.a2}{doi:10.4310/CMS.2017.v15.n8.a2}.

\bibitem{HH18}
M.~Hefter and A.~Herzwurm (2018).
Strong convergence rates for Cox--Ingersoll--Ross processes --- Full parameter range.
\emph{J. Math. Anal. Appl.} \textbf{459}(2), 1079--1101.
\href{https://doi.org/10.1016/j.jmaa.2017.10.076}{doi:10.1016/j.jmaa.2017.10.076}.

\bibitem{HHM19}
M.~Hefter, A.~Herzwurm and T.~M\"uller-Gronbach (2019).
Lower error bounds for strong approximation of scalar SDEs with
non-Lipschitzian coefficients.
\emph{Ann. Appl. Probab.} \textbf{29}(1), 178--216.
\href{https://doi.org/10.1214/18-AAP1411}{doi:10.1214/18-AAP1411}.

\bibitem{HHR25}
M.~Hefter, A.~Herzwurm and K.~Ritter (2025).
On upper and lower bounds for pathwise approximation of scalar SDEs with
reflection.
\emph{J. Complexity} \textbf{90}, 101959.
\href{https://doi.org/10.1016/j.jco.2025.101959}{doi:10.1016/j.jco.2025.101959}.

\bibitem{HJ19}
M.~Hefter and A.~Jentzen (2019).
On arbitrarily slow convergence rates for strong numerical approximations
of Cox--Ingersoll--Ross processes and squared Bessel processes.
\emph{Finance Stoch.} \textbf{23}(1), 139--172.
\href{https://doi.org/10.1007/s00780-018-0375-5}{doi:10.1007/s00780-018-0375-5}.

\bibitem{H93}
S.~L.~Heston (1993).
A closed-form solution for options with stochastic volatility
with applications to bond and currency options.
\emph{Rev. Financ. Stud.} \textbf{6}(2), 327--343.
\href{https://doi.org/10.1093/rfs/6.2.327}{doi:10.1093/rfs/6.2.327}.

\bibitem{HM05}
D.~J.~Higham and X.~Mao (2005).
Convergence of Monte Carlo simulations involving the
mean-reverting square root process.
\emph{J. Comput. Finance} \textbf{8}(3), 35--61.
\href{https://doi.org/10.21314/JCF.2005.136}{doi:10.21314/JCF.2005.136}.

\bibitem{HMR00}
N.~Hofmann, T.~M\"uller-Gronbach and K.~Ritter (2000).
Optimal approximation of stochastic differential equations by
adaptive step-size control.
\emph{Math. Comp.} \textbf{69}(231), 1017--1034.
\href{https://doi.org/10.1090/S0025-5718-99-01177-1}{doi:10.1090/S0025-5718-99-01177-1}.

\bibitem{KH25}
M.~Kamrani and E.~Hausenblas (2025).
An adaptive positive preserving numerical scheme based
on splitting method for the solution of the CIR model.
\emph{Math. Comput. Simulation} \textbf{229}, 673--689.
\href{https://doi.org/10.1016/j.matcom.2024.10.021}{doi:10.1016/j.matcom.2024.10.021}.

\bibitem{KL23}
C.~Kelly and G.~J.~Lord (2023).
An adaptive splitting method for the Cox--Ingersoll--Ross process.
\emph{Appl. Numer. Math.} \textbf{186}, 252--273.
\href{https://doi.org/10.1016/j.apnum.2023.01.014}{doi:10.1016/j.apnum.2023.01.014}.

\bibitem{KLM22}
C.~Kelly, G.~Lord and H.~Maulana (2022).
The role of adaptivity in a numerical method for the
Cox--Ingersoll--Ross model.
\emph{J. Comput. Appl. Math.} \textbf{410}, 114208.
\href{https://doi.org/10.1016/j.cam.2022.114208}{doi:10.1016/j.cam.2022.114208}.

\bibitem{LMS07}
H.~Lamba, J.~C.~Mattingly and A.~M.~Stuart (2007).
An adaptive Euler--Maruyama scheme for SDEs:
convergence and stability.
\emph{IMA J. Numer. Anal.} \textbf{27}(3), 479--506.
\href{https://doi.org/10.1093/imanum/drl032}{doi:10.1093/imanum/drl032}.

\bibitem{MG02}
T.~M\"uller-Gronbach (2002).
The optimal uniform approximation of systems of stochastic
differential equations.
\emph{Ann. Appl. Probab.} \textbf{12}(2), 664--690.
\href{https://doi.org/10.1214/aoap/1026915620}{doi:10.1214/aoap/1026915620}.

\bibitem{MG04}
T.~M\"uller-Gronbach (2004).
Optimal pointwise approximation of SDEs based on Brownian motion at discrete points.
\emph{Ann. Appl. Probab.} \textbf{14}(4), 1605--1642.
\href{https://doi.org/10.1214/105051604000000954}{doi:10.1214/105051604000000954}.

\bibitem{MGY18}
T.~M\"uller-Gronbach and L.~Yaroslavtseva (2018).
A note on strong approximation of SDEs with smooth coefficients that
have at most linearly growing derivatives.
\emph{J. Math. Anal. Appl.} \textbf{467}(2), 1013--1031.
\href{https://doi.org/10.1016/j.jmaa.2018.07.041}{doi:10.1016/j.jmaa.2018.07.041}.

\bibitem{MGY22}
T.~M\"uller-Gronbach and L.~Yaroslavtseva (2022).
A strong order \(3/4\) method for SDEs with discontinuous
drift coefficient.
\emph{IMA J. Numer. Anal.} \textbf{42}(1), 229--259.
\href{https://doi.org/10.1093/imanum/draa078}{doi:10.1093/imanum/draa078}.

\bibitem{MGY23}
T.~M\"uller-Gronbach and L.~Yaroslavtseva (2023).
Sharp lower error bounds for strong approximation of SDEs with
discontinuous drift coefficient by coupling of noise.
\emph{Ann. Appl. Probab.} \textbf{33}(2), 1102--1135.
\href{https://doi.org/10.1214/22-AAP1837}{doi:10.1214/22-AAP1837}.

\bibitem{NSS19}
A.~Neuenkirch, M.~Sz\"olgyenyi and L.~Szpruch (2019).
An adaptive Euler--Maruyama scheme for stochastic differential equations
with discontinuous drift and its convergence analysis.
\emph{SIAM J. Numer. Anal.} \textbf{57}(1), 378--403.
\href{https://doi.org/10.1137/18M1170017}{doi:10.1137/18M1170017}.

\bibitem{NS14}
A.~Neuenkirch and L.~Szpruch (2014).
First order strong approximations of scalar SDEs
defined in a domain.
\emph{Numer. Math.} \textbf{128}(1), 103--136.
\href{https://doi.org/10.1007/s00211-014-0606-4}{doi:10.1007/s00211-014-0606-4}.

\bibitem{QLC26}
Y.~Qiao, C.~Li and W.~Cao (2026).
On scalar autonomous stochastic differential equations with arbitrarily
slow convergence rates for adaptive strong approximation.
Preprint, arXiv:2612.25913.

\bibitem{T26}
A.~Tanaka (2026).
Brownian information and numerical complexity of Markovian
approximations of the Volterra square-root process.
Preprint, arXiv:2612.37253.

\bibitem{YW71}
T.~Yamada and S.~Watanabe (1971).
On the uniqueness of solutions of stochastic differential equations.
\emph{J. Math. Kyoto Univ.} \textbf{11}(1), 155--167.
\href{https://doi.org/10.1215/kjm/1250523691}{doi:10.1215/kjm/1250523691}.

\bibitem{Y17}
L.~Yaroslavtseva (2017).
On non-polynomial lower error bounds for adaptive strong approximation
of SDEs.
\emph{J. Complexity} \textbf{42}, 1--18.
\href{https://doi.org/10.1016/j.jco.2017.04.002}{doi:10.1016/j.jco.2017.04.002}.

\bibitem{Y22}
L.~Yaroslavtseva (2022).
An adaptive strong order 1 method for SDEs with discontinuous
drift coefficient.
\emph{J. Math. Anal. Appl.} \textbf{513}(2), 126180.
\href{https://doi.org/10.1016/j.jmaa.2022.126180}{doi:10.1016/j.jmaa.2022.126180}.

\end{thebibliography}
\end{document}